\documentclass[a4paper,11pt]{amsart}
\usepackage[normalem]{ulem}
\usepackage{longtable}
\usepackage{todonotes}
\usepackage{enumitem}
\usepackage{comment}

\usepackage{xcolor}
\usepackage{graphicx} 
\usepackage{tikz-cd}
\usepackage{stmaryrd}
\usepackage{amsmath}
\usepackage{multirow}
\usepackage{booktabs}
\usepackage{amssymb}

\newcommand{\R}{\mathbb{R}}
\newcommand{\C}{\mathbb{C}}

\newcommand{\Z}{\mathbb{Z}}
\newcommand{\N}{\mathbb{N}}

\renewcommand{\u}{\mathfrak{u}}
 
\newcommand{\z}{\mathfrak{z}}
\newcommand{\g}{\mathfrak{g}}
\newcommand{\gl}{\mathfrak{gl}}
\newcommand{\su}{\mathfrak{su}}
\renewcommand{\sl}{\mathfrak{sl}}
\newcommand{\so}{\mathfrak{so}}
\newcommand{\SU}{\operatorname{SU}}
\newcommand{\SL}{\operatorname{SL}}
\newcommand{\SO}{\operatorname{SO}}

\newcommand{\tr}{\operatorname{tr}}
\newcommand{\I}{\operatorname{I}}

\newcommand{\smatriz}[1]{\ensuremath{\left[\begin{smallmatrix}#1\end{smallmatrix}\right]}}

\newtheorem{thm}{Theorem}[section]
\newtheorem{lemma}[thm]{Lemma}
\newtheorem{prop}[thm]{Proposition}
\newtheorem{cor}[thm]{Corollary}

\theoremstyle{definition}
\newtheorem{defi}[thm]{Definition}
\newtheorem{exa}[thm]{Example}

\theoremstyle{remark}
\newtheorem{rmk}[thm]{Remark}

\numberwithin{equation}{section}

\usepackage{anysize}
\marginsize{2cm}{2cm}{2cm}{2cm}

\title{Invariant $\mathrm{SU}(3)$-structures on compact Clifford--Klein forms}
\author{Anna Fino}
\author{Tommaso Sferruzza}
\author{Alejandro  Tolcachier}

\date{}


\begin{document}

\begin{abstract}
 We classify, up to isomorphism, the  Lie algebra pairs $(\mathfrak g,\mathfrak k)$ associated with six-dimensional non-compact homogeneous spaces $G/K$ admitting invariant $\mathrm{SU}(3)$-structures, where $G$ is a connected reductive Lie group and $K$ is a connected compact subgroup. Assuming that the action is almost effective and excluding spaces of group type, we obtain eight pairs and show that each can be realized by a homogeneous space admitting a compact Clifford–Klein form. We construct explicit invariant $\mathrm{SU}(3)$-structures, compute their intrinsic torsion, and investigate the existence of several distinguished classes. 
Finally, we study the Hitchin flow on some of these
spaces and construct cohomogeneity-one metrics with
full holonomy $\mathrm{G}_2$. In particular, we classify the
maximal regular solutions on $\mathrm{SU(2,1)}/\mathbb{T}^2$ up to
homothety and natural symmetries, obtaining a
one-parameter family of pairwise non-locally-homothetic
metrics, each containing a unique symplectic half-flat
minimal principal orbit.

\end{abstract}

\maketitle

\section{Introduction}

An $\mathrm{SU}(3)$-structure on a six-dimensional manifold is determined by
a pair $(\omega,\psi_+)$ consisting of a non-degenerate $2$-form $\omega$
and a stable $3$-form $\psi_+$ satisfying suitable compatibility conditions.
Such structures play a central role in almost Hermitian geometry and in the
study of special geometries in dimensions six and seven. 
Important classes of  $\mathrm{SU}(3)$-structures include Calabi--Yau,
nearly K\"ahler, half-flat, symplectic half-flat, and balanced structures. Half-flat  $\mathrm{SU}(3)$-structures provide natural initial data for the Hitchin flow leading to metrics with holonomy contained in  $\mathrm{G}_2$ \cite{Hit01}.

The intrinsic torsion of  $\mathrm{SU}(3)$-structures was completely described by Chiossi and Salamon \cite{CS02}, while explicit formulas for the Ricci tensor  in terms of the intrinsic  torsion forms were obtained by Bedulli and Vezzoni \cite{BV07}. 
$\mathrm{SU(3)}$-structures  also play an important
role in supersymmetric string compactifications with fluxes
\cite{GMW,LT}. In particular, coupled $\mathrm{SU(3)}$-structures have
intrinsic torsion in the class
$\mathcal{W}_1^-\oplus\mathcal{W}_2^-$,
which arises in supersymmetric $\mathrm{AdS}_4$
compactifications of type IIA supergravity \cite{LT}.
Moreover, half-flat $\mathrm{SU(3)}$-structures appear naturally in
the context of mirror symmetry with fluxes \cite{GLMW},
while Hitchin's evolution equations have been related
to supersymmetric domain-wall solutions of type IIA
supergravity \cite{MM}.

Invariant $\mathrm{SU}(3)$-structures on homogeneous spaces have been widely studied in the
last two decades since they provide explicit examples of special geometric
structures and often serve as testing grounds for geometric flows and
classification problems. In particular, homogeneous symplectic half-flat
structures  with semisimple transitive group have been classified by Podest\`a and Raffero \cite{PR19},  while  homogeneous
almost complex six-manifolds with semisimple isotropy were classified by
Alekseevsky, Kruglikov and Winther \cite{AKW14}.

In this paper we classify  the pairs of Lie algebras associated with compact Clifford--Klein forms
of non-compact reductive homogeneous spaces endowed with invariant
$\mathrm{SU}(3)$-structures.
Since invariant geometric structures descend to compact
Clifford--Klein forms, this reduces to the classification of the
corresponding homogeneous spaces admitting invariant
$\mathrm{SU}(3)$-structures.  We exclude homogeneous spaces of group type from our
classification. Indeed, in this case the corresponding
six-dimensional Lie algebra is reductive, and hence
either abelian or non-solvable. By a result of Freibert
and Schulte-Hengesbach \cite{FS12}, every non-solvable
six-dimensional Lie algebra admits a half-flat
$\mathrm{SU}(3)$-structure, while the abelian case
is immediate. Thus, the associated Lie group admits
left-invariant half-flat $\mathrm{SU}(3)$-structures. However, these structures need not be
$\operatorname{Ad}(K)$-invariant.

 Our main result is Theorem~\ref{thm: main}, which classifies,
up to isomorphism, the pairs of Lie algebras
$(\mathfrak g,\mathfrak k)$ associated with
six-dimensional non-compact reductive homogeneous
spaces $G/K$ admitting invariant
$\mathrm{SU}(3)$-structures, under the assumptions
of almost effectiveness and excluding spaces of
group type. We obtain eight pairs and show that
each can be realized by a homogeneous space
admitting a compact Clifford--Klein form.
The proof is carried out in two steps. 
First, we classify the possible embeddings of the isotropy  Lie algebra into
the ambient reductive Lie  algebra.
Secondly, for each admissible embedding, we describe the spaces of invariant
differential forms and determine which of them define invariant
$\mathrm{SU}(3)$-structures.

The classification is complemented by a study of the intrinsic torsion of
several distinguished invariant $\mathrm{SU}(3)$-structures.

Among the homogeneous spaces listed in
Theorem~\ref{thm: main}, the spaces $\mathrm{SU(2,1)}/\mathbb{T}^2$ and $\mathrm{SO(4,1)}/\mathrm{U(2)}$,
which can be identified with the twistor
spaces of complex hyperbolic two-space
$\mathbb{CH}^2$ and of real hyperbolic four-space $\mathbb{RH}^4$,
respectively, were already considered by Podestà and Raffero in
their classification of homogeneous symplectic half-flat structures
\cite{PR19} (for the latter, see also Xu's thesis \cite[\S 1.2]{Xu}),
while those with semisimple isotropy, namely $\mathrm{U(2,1)}/\mathrm{SU(2)}$ and
$(\mathrm{SU(3)}\times\mathbb{R})/\mathrm{SU(2)}$ (a covering of $\mathrm{U(3)}/\mathrm{SU(2)}$), were
studied in \cite{AKW14} from the point of view of invariant almost
complex structures.

 Our classification unifies these previous results within the broader
setting of invariant $\mathrm{SU}(3)$-structures. Furthermore, the
study of the intrinsic torsion leads to new compact locally
homogeneous manifolds carrying distinguished invariant
$\mathrm{SU}(3)$-structures, including coupled, co-coupled and
almost CYT structures.  Finally, we investigate the Hitchin flow starting
from invariant half-flat $\mathrm{SU}(3)$-structures
on some of the homogeneous spaces arising in our
classification.  
We derive the corresponding evolution equations
and construct local cohomogeneity-one metrics
with full holonomy $\mathrm{G_2}$.  
In particular, for $\mathrm{SU(2,1)}/\mathbb{T}^2$ we classify the
maximal regular solutions of the Hitchin flow,
up to homothety and natural symmetries, by a
parameter $\kappa\in[0,\infty)$.
All the corresponding metrics have full holonomy
$\mathrm{G_2}$ and full local Killing algebra
$\mathfrak{su}(2,1)$, and distinct values of
$\kappa$ give non-locally-homothetic metrics
(Theorem~\ref{thm:flag-family}). Moreover, each maximal regular
solution contains exactly one symplectic half-flat
principal orbit, which is also the unique minimal
one (Proposition~\ref{prop:minimal-orbit}).

The paper is organized as follows.
In Section~\ref{section2} we review the basic facts on
$\mathrm{SU}(3)$-structures that will be used throughout the paper.
In Section~\ref{section3} we introduce compact Clifford--Klein forms and
establish  the classification according to the isomorphism class of the isotropy subgroup.  In Section~\ref{sec:special} we investigate several distinguished
classes of invariant $\mathrm{SU}(3)$-structures
on the homogeneous spaces arising in the
classification. In Section~\ref{sec:hitchin} we study the Hitchin flow on some of the homogeneous spaces arising in our classification and provide examples yielding cohomogeneity-one metrics with full holonomy $\mathrm{G_2}$.
The appendix contains the Lie algebra models
and the tables used throughout the paper.

\section{Preliminaries on $\mathrm{SU}(3)$-structures} \label{section2}
Let $V$ be a real six-dimensional orientable vector space.  The general linear group  $\mathrm{GL}(V)$ acts on $V$ in a natural way and induces a representation of $\mathrm{GL}(V)$ in the space of $k$-covectors $\bigwedge^kV^*$ of $V$.

\begin{defi} [\cite{Reichel1907,Hit01}]
A form $\psi\in \bigwedge^3V^*$ is said to be \emph{stable} if the orbit of $\psi$ under $\mathrm{GL}(V)$ is open in $\bigwedge^3 V^*$.
\end{defi}
Given a $3$-form $\psi\in\Lambda^3V^*,$
we define the polynomial $P(\psi)$ of degree four as follows. Fix a volume form $\nu\in \bigwedge^6V^*$. The wedge product $\wedge\colon \bigwedge^5 V^*\otimes V^*\rightarrow \bigwedge^6V^*$ induces an isomorphism $A\colon \bigwedge^5V^*\rightarrow V\otimes \bigwedge^6V^*$. Then, we define the linear map $K_{\psi}\colon V\rightarrow V$ by
\[
K_{\psi}(v)\otimes \nu:=A(\iota_{v}\psi\wedge\psi), \qquad v\in V.
\]
We set
\[
P(\psi):=\frac{1}{6}\text{tr}(K_{\psi}^2).
\]
\begin{rmk}
 A stable $3$-form $\psi\in\bigwedge^3V^*$  satisfies $P(\psi)\neq0. $
\end{rmk}
Let us denote by $\bigwedge_+^3V^*$ the orbit of stable $3$-forms for which $P(\psi)<0$. The stabilizer of $\psi\in\bigwedge_+^3V^*$ with respect to the action of $\mathrm{GL^+}(V)$ is isomorphic to $\mathrm{SL}(3,\mathbb C)$, so that any $\psi\in\bigwedge_+^3V^*$ gives rise to an almost complex structure on $V$
\[
J_\psi\colon V\rightarrow V, \qquad J_{\psi}:=\frac{1}{\sqrt{-P(\psi)}}K_\psi,
\]
depending on $\psi$ and $\nu$.  Moreover,  the real $3$-form $J_{\psi}\psi$ is stable and the complex form  $\psi+ iJ_\psi\psi$ is of type $(3,0)$ with respect to $J_{\psi}$ and non-degenerate.

If $M$ is a smooth oriented  six-dimensional manifold, let us denote by $\Omega_+^3(M)$ the space of global sections of $\bigwedge_+^3(T^*M)$, i.e., the open subbundle of $\bigwedge^3(T^*M)$ whose fiber over every point $p\in M$ is $\bigwedge_+^3(T_p^*M)$.

Now let $M$ be a smooth six-dimensional manifold  and consider a non-degenerate $2$-form $\omega\in\Omega^2(M)$ and a stable $3$-form $\psi_+\in\Omega_+^3(M)$. Let $J:=J_{\psi_+}$ be the almost complex structure induced by $\psi_+$ and denote by $\psi_-:=J\psi_+=\psi_+(J\cdot,J\cdot,J\cdot)$.  Throughout the paper, the action of $J$
on differential forms is defined by $(J\alpha)(X_1,\ldots,X_k)
=
\alpha(JX_1,\ldots,JX_k).$

The following can be taken as a definition of an $\mathrm{SU}(3)$-structure.
\begin{defi}
An \emph{$\mathrm{SU}(3)$-structure} on a six-dimensional  oriented smooth manifold $M$ is the datum of a non-degenerate $2$-form $\omega\in\Omega^2(M)$ and a stable $3$-form $\psi_+\in\Omega_+^3(M)$ such that
\begin{enumerate}\label{def:SU(3)}
    \item[(C)] \label{def:1}(compatibility) $\omega\wedge\psi_+=0$, and hence $\omega\in\Omega_{J}^{1,1}(M)$,
    \item[(P)] \label{def:2}(positivity) the covariant symmetric $2$-tensor $h(\cdot,\cdot):=\omega(\cdot,J\cdot)$ defines a Riemannian metric on $M$, 
    \item[(N)] \label{def:3}(normalization) $\psi_+\wedge \psi_-=\frac{2}{3}\omega^3$.
\end{enumerate}

\end{defi}
The \emph{intrinsic torsion}  of an $\mathrm{SU}(3)$-structure is encoded by the exterior derivatives  $d\omega$, $d\psi_+$, and $d\psi_-$. In particular, under the action of $\mathrm{SU}(3)$, the bundles $\bigwedge^2M$ and $\bigwedge^3M$ split as
\begin{align*}
&\textstyle\bigwedge^2M=\R\langle\omega\rangle\oplus \llbracket \,\bigwedge^{2,0} \,\rrbracket\oplus \llbracket\,\bigwedge^{1,1}_0\,\rrbracket,\\
&\textstyle\bigwedge^3M=\R\langle\psi_+\rangle\oplus \R\langle\psi_-\rangle\oplus \omega  \,  \wedge \,  T^* M \oplus \llbracket
 \bigwedge^{2,1}_0\rrbracket,
\end{align*}
where
\begin{align*}
&\textstyle\llbracket \,\bigwedge^{2,0} \,\rrbracket:=\{\phi\in \bigwedge^2 M:J\phi=-\phi\}\\
&\textstyle\llbracket\,\bigwedge^{1,1}_0
 \rrbracket:=\{\phi\in \bigwedge^2 M :J\phi=\phi,\,\,\, \phi\wedge \omega^2=0\}\\
&\textstyle \llbracket
 \bigwedge^{2,1}_0\rrbracket:=\{\phi\in \bigwedge^3 M:\phi\wedge\omega=\phi\wedge\psi_+=\phi\wedge\psi_-=0\}.
\end{align*}
Using  the Hodge star $\ast$-operator induced by $h$, the bundle $\bigwedge^4M$ has an analogous decomposition to $\bigwedge^2M$. As a consequence, the derivatives of $\omega$, $\psi_+$, and $\psi_-$ decompose as follows (see, e.g., \cite{BV07})
\begin{align*}
&d\omega=-\frac{3}{2}\sigma_0\psi_++\frac{3}{2}\pi_0\psi_-+\nu_1\wedge \omega+\nu_3\\
&d\psi_+=\pi_0\omega^2+\pi_1\wedge\psi_+-\pi_2\wedge \omega\\
&d\psi_-=\sigma_0\omega^2+J\pi_1\wedge \psi_+-\sigma_2\wedge \omega,
\end{align*}
where $\pi_0,\sigma_0\in\mathcal{C}^{\infty}(M,\R)$, $\nu_1,\pi_1\in\Gamma(M,\bigwedge^1 M)$, $\pi_2,\sigma_2\in\Gamma(M, \llbracket\bigwedge^{1,1}_0\rrbracket)$, and $\nu_3\in \Gamma(M,\llbracket \bigwedge^{2,1}_0\rrbracket)$ are the \emph{intrinsic torsion forms} of the $\mathrm{SU}(3)$-structure $(\omega,\psi_+)$. According to the classification of Chiossi and Salamon \cite{CS02},
the intrinsic torsion forms correspond to the classes
\begin{align*}
 & W_1^+ \longleftrightarrow \pi_0,
\quad
W_1^- \longleftrightarrow \sigma_0, \\
&W_2^{\pm}\longleftrightarrow(-\pi_2,-\sigma_2)\\
&W_3\longleftrightarrow \nu_3 \\
&W_4\longleftrightarrow \nu_1\wedge \omega \\
 &W_5 \longleftrightarrow \pi_1.
\end{align*}


\section{Compact Clifford--Klein forms and invariant $\mathrm{SU}(3)$-structures}\label{section3}

In this section we classify the pairs of Lie
algebras associated with six-dimensional
non-compact homogeneous spaces admitting
invariant $\mathrm{SU}(3)$-structures. The proof proceeds
by analyzing the possible compact isotropy
subalgebras according to their isomorphism type.

Let $X:=G/K$ be a homogeneous space, where
$G$ is a connected non-compact reductive Lie
group and $K$ is a connected compact subgroup.
Assume that the action of $G$ is almost effective
and that $X$ admits a $G$-invariant
$\mathrm{SU}(3)$-structure. We then have
\begin{enumerate}
\item[(1)] $\dim_{\mathbb R}X
=\dim_{\mathbb R}G-\dim_{\mathbb R}K=6$;
\item[(2)] the isotropy representation
identifies $\mathfrak{k}$ with a Lie
subalgebra of $\mathfrak{su}(3)$.
\end{enumerate}

To obtain compact Clifford--Klein forms,
we also consider the following condition:
\begin{enumerate}
\item[(3)] $G$ admits a cocompact lattice
$\Gamma$.
\end{enumerate}

Condition (3) is not needed for the
classification of the Lie algebra pairs.
We will show that every pair arising
in the classification admits a realization
satisfying this condition.

Let $\Gamma\subset G$ be a torsion-free
cocompact lattice. Since $K$ is compact,
$\Gamma$ acts freely and properly
discontinuously on $G/K$. Thus,
$\Gamma\backslash G/K$ is a compact
locally homogeneous smooth manifold,
called a {\em compact Clifford--Klein form}
of $G/K$.  The  cocompact lattice
problem becomes much subtler when the isotropy is non-compact, see
\cite{Kob89, KY05}. For recent progress on the classification of
standard compact Clifford--Klein forms of homogeneous spaces of
absolutely simple Lie groups, see \cite{BT24}.

Fix an $\operatorname{Ad}(K)$-invariant decomposition
$\mathfrak g=\mathfrak k\oplus\mathfrak m.$
Then
$
T_{eK}(G/K)\cong\mathfrak m,
$
and $G$-invariant tensor fields on $G/K$ are naturally identified with
$\operatorname{Ad}(K)$-invariant tensors on $\mathfrak m$.
 Moreover, every $G$-invariant tensor or $G$-invariant metric structure on $G/K$ induces the same type of tensor or metric structure on $\Gamma\backslash G/K$. 

Since the action is almost effective, the kernel of the
isotropy representation is finite. Thus the isotropy
representation induces an embedding of the Lie algebra
$\mathfrak{k}$ into $\mathfrak{su}(3)$ (see Remark~\ref{rmk:kernel} below).

Consequently, the classification can be
carried out at the level of Lie algebras.
If $\mathfrak{k}=0$, then $G/K$ is a Lie group. Otherwise, up to isomorphism,
\[
\mathfrak{k}\in
\{\mathfrak{su}(3),\mathfrak{su}(2),
\mathfrak{u}(2),\mathbb{R}^2,\mathbb{R}\}.
\]
In the discussion below, the stabilizers
are considered up to local isomorphism.

The classification is carried out in two steps.

\smallskip

\noindent\textit{Step 1.}
For each possible  local isomorphism class of the compact stabilizer $K$, we classify the embeddings  of  its
Lie algebra $\mathfrak{k}$ into reductive Lie algebras
$\mathfrak{g}$ satisfying assumption~(1) and the
almost effectiveness condition.

\smallskip

\noindent\textit{Step 2.}
For each admissible embedding, we determine the  existence of invariant $\mathrm{SU}(3)$-structures on $G/K$ by describing the $\operatorname{Ad}(K)$-invariant $2$- and $3$-forms on $\mathfrak{g}/\mathfrak{k}$ and imposing conditions~(C), (P), and (N) of Definition~\ref{def:SU(3)}.

In what follows, we consider each possible local isomorphism class of the
compact stabilizer $K$ separately. For each class, we first treat the
simple case, then the semisimple case, and finally the reductive case.

We begin with some general observations that considerably reduce the number
of cases that need to be examined.  The following lemma is a
well-known elementary fact, which we include for completeness.

\begin{lemma}\label{rmk semisimple}
Let $\mathfrak{k}$ be a semisimple Lie algebra and let
$\mathfrak{g}=\mathfrak{g}_{ss}\oplus\mathfrak{z}$ be a reductive Lie algebra,
where $\mathfrak{g}_{ss}$ is semisimple and $\mathfrak{z}$ is the center of
$\mathfrak{g}$. If $\phi:\mathfrak{k}\longrightarrow\mathfrak{g}$
is an embedding of Lie algebras, then
$\phi(\mathfrak{k})\subset\mathfrak{g}_{ss}.$
\end{lemma}

\begin{proof}
Let $X\in\mathfrak{k}$. Since
$\mathfrak g=\mathfrak g_{ss}\oplus\mathfrak z,$
we can write
\[
\phi(X)=\phi(X)_{\mathfrak g_{ss}}+\phi(X)_{\mathfrak z}.
\]
Since $\phi$ is a Lie algebra homomorphism and $\mathfrak z$ is central, for every
$X,Y\in\mathfrak k$ we have
\[
\phi([X,Y])
=[\phi(X),\phi(Y)]
=[\phi(X)_{\mathfrak g_{ss}},\phi(Y)_{\mathfrak g_{ss}}]
\in\mathfrak g_{ss}.
\]
On the other hand,
\[
\phi([X,Y])
=\phi([X,Y])_{\mathfrak g_{ss}}
+\phi([X,Y])_{\mathfrak z},
\]
and therefore $\phi([X,Y])_{\mathfrak z}=0.$
Since $\mathfrak k$ is semisimple,
$[\mathfrak k,\mathfrak k]=\mathfrak k,$
it follows that $\phi(X)_{\mathfrak z}=0$ for every
$X\in\mathfrak k$. Hence $\phi(\mathfrak k)\subset\mathfrak g_{ss}.$
\end{proof}

The previous lemma immediately implies that if
$i:K\hookrightarrow G$
is an embedding of reductive Lie groups, with $K$ connected and compact
and $G$ connected and non-compact, then
\[
i(\mathfrak{k}_{ss})\subset\mathfrak{g}_{ss}.
\]

Moreover, since $K$ is compact, the center of $K$ must be embedded into a
compact torus of $G$. More precisely, there exists a maximal compact
torus $T_{\max,\mathrm{cpt}}(G)$ of $G$ such that
\[
i(Z(K))\subset C_G(i(K_{ss}))\cap T_{\max,\mathrm{cpt}}(G).
\]
At the Lie algebra level, this means that 
\[
\left\langle
\exp\bigl(i(\z(\mathfrak{k}))\bigr)
\right\rangle
\subset T_{\max,\mathrm{cpt}}(G),
\]
that is, every element of the abelian subalgebra
$i(\z(\mathfrak{k}))$ acts semisimply on
$\mathfrak g_{\mathbb C}$ with purely imaginary eigenvalues.

\begin{rmk}\label{rmk:kernel}
By assumption, the action of $G$ on $M=G/K$ is almost effective,  meaning that its kernel
is discrete.  Equivalently, 
every  subgroup  of $K$ which   is normal in $G$  is discrete.
At the Lie algebra level, this implies that
$\mathfrak{k}$ contains no non-trivial ideal of $\mathfrak{g}$. 
In particular,
\[
i(\mathfrak{k})\cap\z(\mathfrak g)=\{0\},
\]
and $\mathfrak{k}$ contains no simple ideal of $\mathfrak g$.
Indeed, if
$$\mathfrak g=
\underbrace{\bigoplus_i\mathfrak h_i}_{\mathfrak g_{ss}}
\oplus\z(\mathfrak g),
$$
then
$
\mathfrak h_i\not\subseteq\mathfrak k,$ for every  $i$.
In particular, the kernel of the isotropy representation
$\chi(X)=\mathrm{ad}(X)|_{\mathfrak m}$, $X\in\mathfrak k$, is an ideal of $\mathfrak g$ contained
in $\mathfrak k$ (by the Jacobi identity), hence zero. Therefore, if $G/K$ admits a
$G$-invariant $\mathrm{SU}(3)$-structure, $\mathfrak k$ is isomorphic to its image
$\chi(\mathfrak k)\subseteq\mathfrak{su}(3)$, and $K$ is locally isomorphic to a connected
subgroup of $\mathrm{SU(3)}$.

\end{rmk}

\begin{rmk}\label{rmk:3}  For a real reductive Lie algebra $\mathfrak{g}$,
denoting by $\operatorname{rk}(\mathfrak{g})$ the rank
of its complexification, one has
$\operatorname{rk}(\mathfrak{g})
\equiv \dim\mathfrak{g}\pmod 2.$  
In our setting, $\dim\mathfrak{g}=\dim\mathfrak{k}+6$,
hence
$\operatorname{rk}(\mathfrak{k})
\equiv \operatorname{rk}(\mathfrak{g})\pmod 2.$
Since $\mathfrak{k}$ embeds into $\mathfrak{su}(3)$
via the isotropy representation, we have
$\operatorname{rk}(\mathfrak{k})\in\{1,2\}$. 
Via the isotropy representation, we may regard a Cartan subalgebra of
$\mathfrak{k}$ as a subalgebra of a Cartan subalgebra
$\mathfrak t$ of $\mathfrak{su}(3)$.  We recall that $\dim \mathfrak{t}=2$ and $\mathfrak{t}$ can be represented as
\[
\mathfrak{t}:=\left\{\begin{pmatrix}
 \begin{pmatrix}
         0 & \lambda_1\\
         -\lambda_1 & 0
     \end{pmatrix} & &\\
     & \begin{pmatrix}
         0 & \lambda_2\\
         -\lambda_2 & 0
     \end{pmatrix} &\\
    & & \begin{pmatrix}
         0 & -\lambda_1-\lambda_2\\
         \lambda_1+\lambda_2 & 0
     \end{pmatrix}
\end{pmatrix}: \lambda_1,\lambda_2\in\R\right\}.
\]

Hence, if $\text{rk}(\mathfrak{k})=1$, a maximal trivial $\mathfrak{k}$-module has dimension at most $2$ and $\dim \mathfrak z(\mathfrak{g}
)\leq 2$. If $\text{rk}(\mathfrak{k})=2$,  the isotropy representation has no nonzero trivial submodules,
 and hence  $ \mathfrak z(\mathfrak{g}
) = \{ 0 \}$.
\end{rmk}

\begin{defi} We say that $G/K$ is of \emph{group type} if
$\mathfrak k$ admits an $\operatorname{Ad}(K)$-invariant
complement $\mathfrak l$ which is a Lie subalgebra
of $\mathfrak g$.
\end{defi}

\begin{rmk}\label{rem:group-type}
When $G/K$ is of group type, $\mathfrak l$ is an ideal of
$\mathfrak g$ and, since $\mathfrak g$ is reductive,
$\mathfrak l$ is reductive as well.
As $\dim\mathfrak l=6$, it is either abelian
or non-solvable.
By \cite[Theorem~1.1]{FS12}, every non-solvable
six-dimensional Lie algebra admits a half-flat
$\mathrm{SU}(3)$-structure, while the abelian
case is immediate.

Thus, the corresponding Lie group admits
left-invariant half-flat $\mathrm{SU}(3)$-structures,
although these need not be
$\operatorname{Ad}(K)$-invariant.
 Indeed, the connected subgroup $L\subset G$ with Lie
algebra $\mathfrak l$ is normalized by $K$ and acts
transitively on $G/K$ with discrete isotropy $L\cap K$.
Thus, $G/K$ is diffeomorphic to $L/(L\cap K)$,
and the $G$-invariant $\mathrm{SU}(3)$-structures
on $G/K$ correspond to left-invariant
$\mathrm{SU}(3)$-structures on $L$ which are invariant
under conjugation by $K$.
This corresponds to type III in \cite{AKW14}. We exclude spaces of group type from our
classification.
\end{rmk}

 The following theorem provides the classification of the pairs of Lie algebras associated to six-dimensional non-compact homogeneous spaces admitting invariant $\mathrm{SU}(3)$-structures.

\begin{thm}\label{thm: main}
Let $G$ be a connected non-compact reductive Lie group and $K\subset G$ a
compact connected subgroup. Assume that $G$ acts almost effectively on the
six-dimensional non-compact homogeneous space $G/K$, that $G/K$ admits a
$G$-invariant $\mathrm{SU}(3)$-structure, and that $G/K$ is not of group
type. Then $(\mathfrak g,\mathfrak k)$ is isomorphic to one of the pairs in
the following table.
\begin{center}
\renewcommand{\arraystretch}{1.3}
\begin{tabular}{|l|l|l|}
\hline
$\mathfrak g$ & $\mathfrak k$ & Embedding \\
\hline
$\mathfrak{su}(2,1)\oplus\mathbb R$ & $\langle e_1,e_3,e_4\rangle$ & upper-left $\mathfrak{su}(2)$-block\\
$\mathfrak{su}(3)\oplus\mathbb R$ & $\langle e_1,e_2,e_7\rangle$ & upper-left $\mathfrak{su}(2)$-block\\
$\mathfrak{so}(4,1)$ & $\langle e_2+\tfrac12(e_5+e_8),\,e_3+\tfrac12(e_6+e_9),\,e_4,\,e_7+e_{10}\rangle$ & $\mathfrak u(2)\subset\mathfrak{so}(4)$\\
$\mathfrak{su}(2,1)$ & $\langle e_1,e_2\rangle$ & diagonal torus\\
$\mathfrak{so}(3,1)\oplus\mathbb R$ & $\langle e_6\rangle$ & $\mathfrak{so}(2)\subset\mathfrak{so}(3)$\\
$\mathfrak{su}(2)\oplus\mathfrak{su}(2)\oplus\mathbb R$ & $\langle e_1+e_4\rangle$ & $\mathfrak u(1)$\\
$\mathfrak{su}(2)\oplus\mathfrak{sl}(2,\mathbb R)\oplus\mathbb R$ & $\langle 2e_1+e_4-e_6\rangle$ & $\mathfrak u(1)$\\
$\mathfrak{sl}(2,\mathbb R)\oplus\mathfrak{sl}(2,\mathbb R)\oplus\mathbb R$ & $\langle e_1-e_3+e_4-e_6\rangle$ & $\mathfrak u(1)$\\
\hline
\end{tabular}
\end{center}
The generators are given in the bases of Tables~\ref{table 1} and~\ref{table 2}
(in the direct sums, $e_4,e_5,e_6$ span the second simple summand).

Conversely, each pair in the table has a realization $G/K$ satisfying the
above hypotheses and admitting a compact Clifford--Klein form
$\Gamma\backslash G/K$, where $\Gamma\subset G$ is a torsion-free cocompact
lattice.
\end{thm}

\begin{proof}
We first show that $(\mathfrak g,\mathfrak k)$ is one of the pairs in the table. The invariant $\mathrm{SU}(3)$-structures on each of the corresponding spaces are described in Section~\ref{sec:special}, which proves the converse. At the end of the proof we show that each $G$ admits a torsion-free cocompact lattice.

First, we consider the case of a simple stabilizer.

 \subsection*{\textit{ Case $K=\mathrm{SU(3)}$}}

By Remark~\ref{rmk:3}, $\mathfrak g$ must be semisimple, as
$\operatorname{rk}(\mathfrak k)=2$. The only non-compact simple
$14$-dimensional Lie group is $\mathrm{G}_{2(2)}$. However, the dimension of the
maximal compact subgroup of $\mathrm{G}_{2(2)}$ is $6$, whereas
$\dim \mathrm{SU(3)}=8$. Hence $\mathrm{SU(3)}$ cannot embed into $\mathrm{G}_{2(2)}$.

Allowing $G$ to be semisimple but not simple, the only possibility is,
up to local isomorphism, $G=\mathrm{SU(3)}\times G'$, where $G'$ is a non-compact $6$-dimensional
semisimple Lie group. However, $K$ has to embed into the $\mathrm{SU(3)}$ factor, contradicting the
almost effectiveness of the action of $G$ on $G/K$. This agrees with
\cite[Theorem~1]{AKW14}, where the only case with isotropy $\mathfrak{su}(3)$ is the compact
space $S^6=\mathrm{G_2}/\mathrm{SU(3)}$, which is excluded since $\mathrm{G_2}$ is compact.


\subsection*{\textit{ Case $K=\mathrm{SU(2)}$}}

Every $G$-invariant $\mathrm{SU}(3)$-structure on $G/K$ induces a
$G$-invariant almost complex structure. The six-dimensional homogeneous
almost complex manifolds with semisimple isotropy are classified, up to
coverings and quotients by discrete central subgroups, in
\cite[Theorem~1]{AKW14}. Among them, those with $G$ reductive and $K$
compact are:
\begin{itemize}
\item $\mathrm{U(3)}/\mathrm{SU(2)}$ and $\mathrm{U(2,1)}/\mathrm{SU(2)}$, with $K$ embedded as an upper-left
block (type II$_1$, case A1.4 in \cite{AKW14}). Since we require $G$
non-compact, in the first case we take the covering $G=\mathrm{SU(3)}\times\R$ of $\mathrm{U(3)}$.
\item $(\mathrm{SU(2)}\times \mathrm{SU(2)}\times \mathrm{SU(2)})/\mathrm{SU(2)}_{\mathrm{diag}}$ (case A2.1),
which is compact and hence excluded.
\item $(\mathrm{SL}(2,\mathbb C)\times \mathrm{SU(2)})/\mathrm{SU(2)}_{\mathrm{diag}}$ (type III, case
A2.2). This space is of group type: the ideal $\mathfrak{sl}(2,\mathbb C)\oplus0$
is an $\mathrm{Ad}(K)$-invariant complement of $\mathfrak k$.
Hence it is excluded.
\end{itemize}
The remaining cases with isotropy $\mathfrak{su}(2)$ in \cite{AKW14}
(A1.1--A1.3, A2.3, A2.4) have non-reductive $\mathfrak g$.

In the bases of Table~\ref{table 1}, extended by a central direction $e_9$
(with $e_9=\mathrm{diag}(i,i,i)$ in the case of $\mathfrak u(2,1)$), the
upper-left block is $\mathfrak k=\langle e_1,e_3,e_4\rangle$ in
$\mathfrak u(2,1)$ and $\mathfrak k=\langle e_1,e_2,e_7\rangle$ in
$\mathfrak{su}(3)\oplus\R$. The invariant $\mathrm{SU}(3)$-structures on the
corresponding homogeneous spaces are described in Section~\ref{sec:special}.
Both $\mathrm U(2,1)$ and $\mathrm{SU(3)}\times\R$ admit cocompact lattices: for $\mathrm U(2,1)$
this follows from \cite{Bor63,Sel62}, since its center is compact, while for
$\mathrm{SU(3)}\times\R$ one can simply take $\{1\}\times\mathbb{Z}$.

\medskip

 The case $K=\mathrm{SO}(3)$ is also covered by
the classification of semisimple isotropy in \cite{AKW14}
and yields no additional Lie algebra pairs
under our assumptions.

\medskip

We next consider the case of a reductive stabilizer. Since the only
possibility is $K=\mathrm U(2)$, we have $\dim_{\mathbb R}G=\dim_{\mathbb R}K+6=10.$
Moreover, since $\operatorname{rk}(\mathrm U(2))=2$, Remark~\ref{rmk:3}
implies that $G$ must be semisimple. On the other hand, simple Lie
algebras of dimension smaller than $10$ appear only in dimensions
$3$, $6$, and $8$. Hence, $G$ must be simple.

\subsection*{\textit{ Case $K=\mathrm{U(2)}$}}
By the classification of real simple Lie algebras, $\mathfrak g$ is one of
the non-compact simple Lie algebras of dimension $10$, namely
$\mathfrak{so}(4,1)\cong\mathfrak{sp}(1,1)$ or
$\mathfrak{so}(3,2)\cong\mathfrak{sp}(4,\R)$ \cite[Chapter~X]{H79}. In both
cases, since every compact subgroup of $G$ is conjugate into a maximal compact
subgroup, we may assume that $\mathfrak k$ is contained in the maximal compact
subalgebra of $\mathfrak g$.

\subsubsection*{$\bullet\,\,\mathfrak g=\mathfrak{so}(3,2)$}
Consider the basis of $\mathfrak{so}(3,2)$ given in Table~\ref{table 2}. Its
maximal compact subalgebra $\mathfrak{so}(3)\oplus\mathfrak{so}(2)
=\langle e_1,e_2,e_3,e_4\rangle$ has dimension four, where $e_4$ generates
$\mathfrak{so}(2)$, so $\mathfrak k=\langle e_1,e_2,e_3,e_4\rangle$, and
$\mathfrak m=\langle e_5,\dots,e_{10}\rangle$ is an invariant complement.
Since $[e_4,e_5]=-e_6$, $[e_4,e_6]=e_5$, $[e_4,e_7]=-e_8$, $[e_4,e_8]=e_7$,
$[e_4,e_9]=-e_{10}$ and $[e_4,e_{10}]=e_9$, we have
$\chi(e_4)^2=-\mathrm{Id}$. If there were an invariant
$\mathrm{SU}(3)$-structure, $\chi(e_4)$ would be a traceless skew-Hermitian
matrix in a unitary basis of $\mathfrak m\cong\C^3$, with eigenvalues
$i\lambda_1,i\lambda_2,i\lambda_3$ such that $\lambda_1+\lambda_2+\lambda_3=0$;
but $\chi(e_4)^2=-\mathrm{Id}$ forces $\lambda_j=\pm1$, and a sum of three
numbers $\pm1$ is never $0$. Hence no invariant $\mathrm{SU}(3)$-structure
exists.

\subsubsection*{$\bullet\,\,\g=\so(4,1)$}
Consider the basis of $\so(4,1)$ given in Table~\ref{table 2}. Its maximal
compact subalgebra is
$\so(4)=\langle e_2,e_3,e_4,e_5+e_8,e_6+e_9,e_7+e_{10}\rangle
\cong\su(2)\oplus\su(2)$. A subalgebra of $\su(2)\oplus\su(2)$ isomorphic to
$\u(2)=\su(2)\oplus\R$ cannot contain the diagonal $\su(2)$, whose centralizer
is trivial. Hence it is one simple factor plus a one-dimensional subalgebra of
the other factor, which is unique up to conjugation. The two choices of factor
are interchanged by conjugation by $\operatorname{diag}(-1,1,1,1,-1)$, which is
an automorphism of $\so(4,1)$. Hence, up to isomorphism,
\[
\mathfrak k=\left\langle e_2+\tfrac12(e_5+e_8),\ e_3+\tfrac12(e_6+e_9),\ e_4,\ e_7+e_{10}\right\rangle,
\]
where the first two generators and $e_4+\tfrac12(e_7+e_{10})$ span a simple
factor of $\so(4)$, and $e_4-\tfrac12(e_7+e_{10})$ spans a $\u(1)$ in the
other one. Its invariant $\mathrm{SU}(3)$-structures are described in
Section~\ref{sec:special}.

\smallskip

We conclude the proof by considering the case of an abelian stabilizer.
Since $K$ is a connected compact abelian subgroup of $\mathrm{SU(3)}$ and
$\operatorname{rk}(\mathrm{SU(3)})=2$, the only possibilities are $K=\mathrm U(1)\times \mathrm U(1)$ or $K=\mathrm U(1).$


\subsection*{\textit{ Case $K=\mathrm U(1)\times \mathrm U(1)$.}}

By Remark~\ref{rmk:3} and dimension arguments, $G$ must again be simple.
We then determine the possible non-compact simple $8$-dimensional Lie
groups: up to local isomorphism, the only possibilities are
$\SL(3,\mathbb R)$ or $\SU(2,1)$.

\subsubsection*{$\bullet\,\,\mathfrak g=\mathfrak{sl}(3,\mathbb R)$}

The maximal compact subalgebra of $\mathfrak{sl}(3,\mathbb R)$ is
$\mathfrak{so}(3)$, which has rank one. Since every compact subgroup of
$\SL(3,\mathbb R)$ is conjugate into $\SO(3)$, $\SL(3,\mathbb R)$ contains no
two-dimensional compact torus, and hence this case does not occur.

\subsubsection*{$\bullet\,\,\mathfrak g=\mathfrak{su}(2,1)$}

A maximal compact subalgebra of $\mathfrak{su}(2,1)$ is
$\mathfrak s(\mathfrak u(2)\oplus\mathfrak u(1))$, of rank two. Hence $K$,
being a two-dimensional torus, is conjugate to a maximal torus of
$\mathrm {S(U(2)}\times \mathrm{ U(1)})$, and thus to the diagonal one, with Lie algebra
$\langle e_1,e_2\rangle$. This gives $\mathrm{SU}(2,1)/\mathbb{T}^2$, whose
invariant $\mathrm{SU}(3)$-structures are described in
Section~\ref{sec:special}.

\smallskip


\subsection*{\textit{ Case $K=\mathrm{U(1)}$.}}
We look for non-compact Lie groups of dimension $7$. By Remark~\ref{rmk:3},
$\dim Z(G)\leq 2$, so the semisimple part of $G$ has dimension $7$, $6$ or $5$.
Since there are no semisimple Lie groups of dimension $5$ or $7$, we get
$\dim Z(G)=1$. Up to local isomorphism, the only possibilities for $G$ are
\[
\mathrm{SO(3,1)}\times \mathbb R,\quad
\mathrm{SL}(2,\mathbb R)\times \mathrm{SL}(2,\mathbb R)\times\mathbb R, \quad
\mathrm{SU(2)}\times \mathrm{SU(2)}\times\mathbb R,\quad
\mathrm{SU(2)}\times \mathrm{SL}(2,\mathbb R)\times\mathbb R.
\]
In each case $\mathfrak k$ is spanned by $X=X_{s s}+\varepsilon e_7$, where
$X_{ss}\neq0$ since $\mathfrak k\cap\mathfrak z=0$, and, after rescaling $e_7$,
$\varepsilon\in\{0,1\}$.  If $\varepsilon=1$, the ideal $\g_{ss}$ is an
$\mathrm{Ad}(K)$-invariant complement of $\mathfrak k$, so $G/K$ is of group type.
Hence we may assume $\varepsilon=0$.

Since $\varepsilon=0$ and $K$ is compact, up to conjugation
$\mathfrak k=\R X$ with $X$ in a fixed maximal torus $\mathfrak t$ of a
maximal compact subalgebra of $\g_{ss}$.

\subsubsection*{$\bullet\,\,\g=\so(3,1)\oplus \u(1)$}
Here $\mathfrak t=\R e_6\subset\so(3)=\langle e_4,e_5,e_6\rangle$, so
$\mathfrak k=\langle e_6\rangle$.

\subsubsection*{$\bullet\,\,\g=\sl(2,\R) \oplus \sl(2,\R) \oplus \u(1)$}
Here $\mathfrak t=\langle e_1-e_3,\,e_4-e_6\rangle$, so
$\mathfrak k=\langle a(e_1-e_3)+b(e_4-e_6)\rangle$ with $a^2+b^2\neq0$. The
complex eigenvalues of the isotropy are $\pm2ia$, $\pm2ib$ and $0$, so
$\chi(\mathfrak k)\subset\mathfrak{su}(3)$ forces $b=\pm a\neq0$. Rescaling and applying an
automorphism of the second factor, we may assume $a=b=1$.

\subsubsection*{$\bullet\,\,\g=\su(2) \oplus \sl(2,\R) \oplus \u(1)$}
Here $\mathfrak t=\langle e_1,\,e_4-e_6\rangle$, so
$\mathfrak{k}=\langle ae_1+b(e_4-e_6)\rangle$ with $a^2+b^2\neq 0$. The complex
eigenvalues of the isotropy are $\pm ia$, $\pm2ib$ and $0$, so $a=\pm2b\neq0$, and
as before we may assume $a=2$, $b=1$.

\subsubsection*{$\bullet\,\,\g=\su(2)\oplus \su(2)\oplus \u(1)$}
Here $\mathfrak t=\langle e_1,e_4\rangle$, so $\mathfrak k=\langle ae_1+be_4\rangle$.
The complex eigenvalues of the isotropy are $\pm ia$, $\pm ib$ and $0$, so
$b=\pm a\neq0$, and as before we may assume $a=b=1$.

\medskip

Finally, connected semisimple
Lie groups admit torsion-free cocompact lattices \cite{Bor63,BHC62,Sel62}; for $G_{ss}\times\R$ we
take $\Gamma\times\Z$, and for $G_{ss}\times \mathrm{U(1)}$ we take $\Gamma\times\{1\}$.
\end{proof}

\begin{rmk}
The isotropy subalgebras obtained in the proof of Theorem~\ref{thm: main} agree, up to conjugation, with the classifications of subalgebras of the simple factors of $\mathfrak g$ used in this paper: for $\mathfrak{sl}(2,\R)$ and $\mathfrak{su}(2)$ \cite{PW77,AOS25}, for $\mathfrak{so}(3,1)$ \cite{BGT22}, for $\mathfrak{sl}(3,\R)$, $\mathfrak{su}(3)$, and $\mathfrak{su}(2,1)$ \cite{DdG25}, and for $\mathfrak{so}(4,1)$ and $\mathfrak{so}(3,2)$ \cite{PSWZ77}.
\end{rmk}

\begin{rmk}
None of the spaces of Theorem~\ref{thm: main} is of group type. Indeed, by
Remark~\ref{rem:group-type}, a complement as in the definition would be a
six-dimensional ideal of $\g$. In the first four rows of the table,
$\mathfrak g$ has no six-dimensional ideals, and in the last four the only one is
$\mathfrak g_{ss}$, which contains $\mathfrak k$.
Some of these spaces are still diffeomorphic to non-unimodular Lie groups
not normalized by $K$, which have no lattices. For instance, we have $\mathrm U(2,1)/\SU(2)\cong MAN\cdot Z$, where $\SU(2,1)=K_0AN$ is an Iwasawa decomposition,
$M$ is the centralizer of $A$ in $K_0$, and $Z$
is the center of $\mathrm U(2,1)$.
\end{rmk}

\section{Intrinsic torsion and special classes of invariant
$\mathrm{SU}(3)$-structures
}
\label{sec:special}

In this section we investigate which of the homogeneous spaces
classified in Theorem~\ref{thm: main} admit distinguished classes of
invariant $\mathrm{SU}(3)$-structures, including half-flat,
symplectic half-flat, coupled, co-coupled, generalized
Calabi--Yau, quasi-K\"ahler and nearly K\"ahler structures.

For each space $G/K$ of Theorem~\ref{thm: main}, let $\mathfrak k\subset\mathfrak g$ be the
isotropy subalgebra determined in the proof of the theorem, in the bases of
Tables~\ref{table 1} and~\ref{table 2}. We fix an $\mathrm{Ad}(K)$-invariant complement
$\mathfrak m$ and a basis $\{e_1,\dots,e_6\}$ of it, with dual basis $\{e^i\}$. On invariant
forms, the exterior differential is determined by $d\alpha(X,Y)=-\alpha([X,Y]_{\mathfrak m})$.
We first describe the invariant $2$- and $3$-forms and impose conditions (C), (P) and (N) of
Definition~\ref{def:SU(3)}. This gives all invariant $\mathrm{SU}(3)$-structures and, in
particular, proves the converse part of Theorem~\ref{thm: main}. We then compute their
intrinsic torsion and determine which special classes occur.

We begin by recalling these classes in terms of the intrinsic torsion
forms. An $\mathrm{SU}(3)$-structure is said to be

\begin{itemize}

\item \emph{half-flat}  (HF) if
$
d(\omega^2)=0,\quad d\psi_+=0,
$
or equivalently,
$
\pi_0=\pi_1=\nu_1=\pi_2=0;
$

\item \emph{symplectic half-flat}  (SHF) if
$
d\omega=0,\quad d\psi_+=0,
$
or equivalently,
$
\pi_0=\sigma_0=\pi_1=\nu_1=\pi_2=\nu_3=0;
$

\item \emph{coupled} if it is half-flat  and
$
d\omega=-\frac32\sigma_0\psi_+,
$  with $\sigma_0\neq 0$,
or equivalently,
$
\pi_0=\pi_1=\nu_1=\pi_2=\nu_3=0, \,  \sigma_0 \neq 0$;

\item  \emph{co-coupled} if it is half-flat and
$d\psi_-=\sigma_0\omega^2,$ with $\sigma_0\neq0$,
or equivalently,
$\pi_0=\pi_1=\nu_1=\pi_2=\sigma_2=0, \, \sigma_0 \neq 0$;

\item  \emph{generalized Calabi--Yau} (GCY) (cf.~\cite{DT})
if $d\omega=0$ and the complex volume form is parallel
with respect to the Chern connection, or equivalently,
$\pi_0=\sigma_0=\pi_1=\nu_1=\nu_3=0$;

\item \emph{quasi-K\"ahler}  (QK) if
$
d\omega=-\frac{3}{2}\sigma_0\psi_++\frac{3}{2}\pi_0\psi_-$, or equivalently, $
\nu_1=\nu_3=0;
$
 
\item \emph{nearly K\"ahler}  (NK) if
$\pi_2=\sigma_2=\pi_1=\nu_1=\nu_3=0$.
In the strict case, after a suitable rescaling
and a constant phase rotation, one can arrange
$d\omega=3\psi_+,\, \,  d\psi_-=-2\omega^2.$

\item with \emph{totally skew-symmetric Nijenhuis tensor} if
$\widehat N_J(X,Y,Z)=g(N_J(X,Y),Z)$ is a $3$-form, where
$N_J(X,Y)=[X,Y]+J[JX,Y]+J[X,JY]-[JX,JY]$, or equivalently (\cite[Proposition 4.1]{FinoFowdar}), $\pi_2=\sigma_2=0$;

\end{itemize}



 The following diagram summarizes the relations between
these classes and the conditions on the Nijenhuis tensor
$N_J$ of the associated almost complex structure $J$.
The arrows indicate implications, while the torsion forms
in parentheses are those that may be non-zero, unless
explicit conditions are specified.
 \begin{center}
\begin{tikzpicture}[
    >=stealth,
    every node/.style={font=\small, align=center},
    line width=0.5pt
]

\node (NK) at (-0.5,4.2)
    { strict $\mathrm{NK}$ (normalized)\\$(\sigma_0=-2)$};

\node (C) at (-2.9,2.6)
    {Coupled\\$(\sigma_0\neq 0,\sigma_2)$};

\node (CC) at (1.5,2.6)
    {Co-coupled\\$(\sigma_0\neq 0,\nu_3)$};

\node (SHF) at (4.8,2.6)
    {$\mathrm{SHF}$\\$(\sigma_2)$};

\node (QK) at (-3.6,0.8)
    {$\mathrm{QK}$\\$(\nu_1=\nu_3=0)$};

\node (HF) at (0.5,0.8)
    {$\mathrm{HF}$\\$(\sigma_0,\sigma_2,\nu_3)$};

\node (GCY) at (4.8,0.8)
    {$\mathrm{GCY}$\\$(\pi_2,\sigma_2)$};

\draw[->] (NK) -- (C);
\draw[->] (NK) -- (CC);

\draw[->] (C) -- (QK);
\draw[->] (C) -- (HF);
\draw[->] (CC) -- (HF);

\draw[->] (SHF) -- (HF);
\draw[->] (SHF) -- (GCY);

\node (NJ0) at (8,2.6)
    {$N_J=0$\\$(\pi_1,\nu_1,\nu_3)$};

\node (NJS) at (8,0.8)
    {$N_J$ totally skew-symmetric\\
     $(\pi_2=\sigma_2=0)$};

\draw[->] (NJ0) -- (NJS);

\end{tikzpicture}
\end{center}

Notice that every symplectic half-flat $\mathrm{SU}(3)$-structure is
generalized Calabi--Yau, 
whereas the converse does not hold in general.

$\mathrm{SU}(3)$-structures for which the Nijenhuis tensor $N_J$ of
the associated almost complex structure $J$ is totally
skew-symmetric play a distinguished role in almost Hermitian
geometry.  Identifying the
Nijenhuis tensor with the $(3,0)$-tensor
$\widehat N_J(X,Y,Z)=g(N_J(X,Y),Z),
$
the tensor $\widehat N_J$ is a $3$-form if and only if
$\pi_2=\sigma_2=0.$
In this case,
$\widehat N_J=-2\pi_0\psi_+-2\sigma_0\psi_-,
$
and,  by \cite[Theorem~10.1]{FI02}, there exists a unique Hermitian connection  $\nabla^B$ with totally
skew-symmetric torsion, called the
Bismut connection. Its torsion $3$-form is
$T^B=Jd\omega-\widehat N_J.
$
In terms of the intrinsic torsion forms, this becomes
$$
T^B=
\frac12\pi_0\psi_+
+\frac12\sigma_0\psi_-
+J\nu_1\wedge\omega+J\nu_3.
$$
Following \cite{FinoFowdar}, such a structure is called
\emph{almost SKT} if $dT^B=0$
and \emph{almost CYT} if the Bismut--Ricci form vanishes:
$\rho^B=0.
$
When $J$ is integrable, these notions reduce to the usual notions of
SKT  (pluriclosed) and CYT structures, respectively.

The Ricci form of the
Bismut connection can be expressed in terms of the intrinsic torsion forms, as follows:
\begin{thm}[{\cite[Theorem~4.6]{FinoFowdar}}]\label{thm:FF-rhoB}
Let $(M,\omega,\psi_+)$ be a $6$-manifold endowed with an $\mathrm{SU}(3)$-structure whose
Nijenhuis tensor is totally skew-symmetric. Writing
\[
\rho^B=(\rho^B)_0\,\omega+(\rho^B)^2_6+(\rho^B)^2_8\in
\Lambda^2=\langle\omega\rangle\oplus\Lambda^2_6\oplus\Lambda^2_8,
\]
we have
\begin{align*}
(\rho^B)_0&=-\tfrac23\,\delta\nu_1+\tfrac13\,\delta\pi_1-\tfrac43\,|\nu_1|^2
+\tfrac23\,g(\pi_1,\nu_1),\\
(\rho^B)^2_6\wedge\psi_+&=\Big(-*(d\nu_1\wedge\psi_+)+J(d\pi_0)+2\sigma_0\nu_1
-\sigma_0\pi_1\Big)\wedge\omega^2,\\
(\rho^B)^2_8&=\pi^2_8\Big(2\,\delta(\nu_1\wedge\omega)+d(J\pi_1)
-2*(\nu_1\wedge J\nu_3)+2\,\nu_1\wedge J\nu_1\Big),
\end{align*}
where $\pi^2_8$ denotes the projection onto $\Lambda^2_8$.
\end{thm}

\begin{rmk}\label{rem:pi8}
In the notation of Definition~\ref{def:SU(3)}, the spaces $\Lambda^2_6$ and $\Lambda^2_8$
of \cite{FinoFowdar} are $[\![\Lambda^{2,0}]\!]$ and $[\![\Lambda^{1,1}_0]\!]$,
respectively. Since $J^2=\mathrm{Id}$ on $2$-forms, every $2$-form splits as
$\alpha=\tfrac12(\alpha+J\alpha)+\tfrac12(\alpha-J\alpha)$, where
$\tfrac12(\alpha-J\alpha)\in[\![\Lambda^{2,0}]\!]$ and
$\tfrac12(\alpha+J\alpha)\in\R\langle\omega\rangle\oplus[\![\Lambda^{1,1}_0]\!]$. Writing
$\tfrac12(\alpha+J\alpha)=c\,\omega+\beta$ with $\beta\in[\![\Lambda^{1,1}_0]\!]$ and
wedging with $\omega^2$, we get $\alpha\wedge\omega^2=c\,\omega^3$, since
$\beta\wedge\omega^2=0$ and $J\alpha\wedge\omega^2=J(\alpha\wedge\omega^2)=\alpha\wedge\omega^2$.
Hence the projection of $\alpha$ onto $[\![\Lambda^{1,1}_0]\!]$ is
\[
\pi^2_8(\alpha)=\tfrac12\big(\alpha+J\alpha\big)-c\,\omega,
\qquad\text{where } \alpha\wedge\omega^2=c\,\omega^3 .
\]
\end{rmk}

As a consequence of Theorem~\ref{thm:FF-rhoB}, one obtains the following sufficient
condition for the vanishing of the Bismut Ricci form.

\begin{cor}[{\cite[Corollary~4.8]{FinoFowdar}}]\label{cor:FF-pi1}
Let $(M,\omega,\psi_+)$ be a $6$-manifold endowed with an $\mathrm{SU}(3)$-structure whose
Nijenhuis tensor is totally skew-symmetric. If $\pi_1=2\nu_1$, then $\rho^B=0$.
\end{cor}

\subsection{General obstructions}

Before studying each space separately, we derive some restrictions on the
special classes that hold for all the homogeneous spaces of
Theorem~\ref{thm: main}. Throughout, $(\omega,\psi_+)$ denotes a $G$-invariant
$\mathrm{SU}(3)$-structure on one of them.

We first show that a central factor of odd dimension is an obstruction to the
existence of invariant symplectic forms.

\begin{lemma}\label{lem:nosymplectic-cocycle}
Let $G$ be a connected Lie group with reductive Lie algebra
$\g=\g_{ss}\oplus\mathfrak z(\g)$, and let $K\subset G$ be a closed subgroup
with $\mathfrak k\subseteq\g_{ss}$. If $G/K$ admits a $G$-invariant symplectic form, then
$\dim\mathfrak z(\g)$ is even.
\end{lemma}

\begin{proof}
An invariant closed $2$-form on $G/K$ pulls back to a closed $2$-form
$\alpha\in\Lambda^2\g^*$ with $\mathfrak k\subseteq\ker\alpha$. Since $\mathfrak z(\g)$ is central, closedness gives
$\alpha([\g_{ss},\g_{ss}],\mathfrak z(\g))=0$, and since $\g_{ss}=[\g_{ss},\g_{ss}]$ is semisimple, we get
$\alpha(\g_{ss},\mathfrak z(\g))=0$ (cf.~\cite[Lemma~5.2]{ZB80}). Since
$\mathfrak k\subseteq\g_{ss}$, the decomposition
$\g/\mathfrak k=\g_{ss}/\mathfrak k\oplus\mathfrak z(\g)$ is $\alpha$-orthogonal, so if
$\alpha$ were nondegenerate on $\g/\mathfrak k$, its restriction to
$\mathfrak z(\g)$ would be nondegenerate, and $\dim\mathfrak z(\g)$ would be even.
\end{proof}

\begin{cor}\label{cor:nosymplectic}
Among the homogeneous spaces of Theorem~\ref{thm: main}, exactly the twistor spaces
$\SO(4,1)/\mathrm U(2)$ and $\SU(2,1)/\mathbb{T}^2$ admit invariant symplectic forms.
\end{cor}

\begin{proof}
Both twistor spaces carry invariant symplectic half-flat structures \cite{PR19}
(for $\mathrm{SO}(4,1)/\mathrm{U}(2)$ see also \cite{Xu}). 
The six remaining spaces of Theorem \ref{thm: main} have $\dim\mathfrak z(\g)=1$ and $\mathfrak k\subseteq {\mathfrak g}_{ss}$, so they
admit no invariant symplectic form by Lemma~\ref{lem:nosymplectic-cocycle}. 
\end{proof}

\begin{rmk} \label{Remark7}
None of the homogeneous spaces listed in Theorem~\ref{thm: main} admits an invariant
nearly K\"ahler $\mathrm{SU}(3)$-structure. Indeed, as observed by Butruille
\cite[Lemma 5.1]{Butruille2010}, every homogeneous strict nearly K\"ahler
six-manifold is compact. This excludes the strict case, since all the spaces in
Theorem~\ref{thm: main} are non-compact. On the other hand, a non-strict nearly
K\"ahler structure is K\"ahler. Such structures are excluded by
Lemma~\ref{lem:nosymplectic-cocycle} for the spaces with non-trivial center, and by
the description of invariant $\mathrm{SU}(3)$-structures on the two twistor spaces for the
remaining cases.
\end{rmk}

We now turn to structures with nonzero totally skew-symmetric Nijenhuis tensor. We first
show that, on the spaces of Theorem~\ref{thm: main}, such structures are
automatically almost CYT. Using this, together with a direct computation in the
two cases not covered by the general argument, we prove that none of these spaces
admits an invariant almost SKT structure with nonzero totally skew-symmetric
Nijenhuis tensor.

\begin{lemma}\label{lem:aCYT}
If the Nijenhuis tensor of $J$ is totally skew-symmetric and nonzero, then
$\pi_1=2\nu_1$. In particular $\rho^B=0$, i.e.\ the structure is almost CYT.
\end{lemma}

\begin{proof} 
Since $\pi_2=\sigma_2=0$, the identity \cite[(36)]{FinoFowdar} reads
\[
J(d\sigma_0)-d\pi_0-\pi_0(2\nu_1-\pi_1)+\sigma_0J(2\nu_1-\pi_1)=0 .
\]
By invariance, $\pi_0$ and $\sigma_0$ are constant. Moreover, the Nijenhuis tensor equals
$-2\pi_0\psi_+-2\sigma_0\psi_-$ by \cite[Proposition~4.1]{FinoFowdar}, so
$(\pi_0,\sigma_0)\neq(0,0)$. Hence $-\pi_0\,\mathrm{Id}+\sigma_0J$ is invertible on
$1$-forms, which gives $\pi_1=2\nu_1$. The last claim follows from
Corollary~\ref{cor:FF-pi1}.
\end{proof}

\begin{prop}\label{prop:ACYT-ASKT}
Assume that the Nijenhuis tensor of $J$ is totally skew-symmetric and that
$(\omega,\psi_+)$ is both almost CYT and almost SKT. Then the induced metric $g$ has
nonnegative Ricci curvature, and $\mathfrak g$ has no noncompact simple ideal.
\end{prop}

\begin{proof}  By Theorem~\ref{thm: main}, we may work on a compact
Clifford--Klein form carrying the same invariant
structure. Its Lee form $\theta$ satisfies
$\delta\theta=0$, since $\delta\theta$ is constant
by invariance and its integral vanishes.
Since $\rho^B=0$ and $dT^B=0$,
\cite[Corollary~5.3]{FinoSaavedra26} then gives
$\operatorname{Ric}^B=0$.
Since $dT^B=0$, the formula $\mathrm{Ric}^B=\mathrm{Ric}^g-\tfrac14(T^B)^2+\tfrac12\delta T^B$
of \cite[(27)]{FinoFowdar} then gives
\[
\mathrm{Ric}^g(X,X)=\tfrac14\sum_{i,j}T^B(X,e_i,e_j)^2\geq0 .
\]
Since the metric descends to a compact
Clifford--Klein form, the Cheeger--Gromoll
splitting theorem \cite{CG71} implies that
the universal cover of $G/K$ is isometric to a product $N\times\R^k$ with $N$ compact.
Its isometry algebra is therefore of the form
$\mathfrak c\oplus(\mathfrak{so}(k)\ltimes\R^k)$ with $\mathfrak c$ compact. By almost
effectiveness, $\mathfrak g$ injects into this algebra. A noncompact simple ideal of
$\mathfrak g$ would project injectively to $\mathfrak c\oplus\mathfrak{so}(k)$ modulo the
abelian ideal $\R^k$, since its kernel would be abelian and hence zero, and this is
impossible.
\end{proof}

\begin{cor}\label{cor:noASKT}
None of the homogeneous spaces of Theorem~\ref{thm: main} admits an invariant almost SKT
$\mathrm{SU}(3)$-structure with nonzero totally skew-symmetric Nijenhuis tensor.
\end{cor}

\begin{proof}
By Lemma~\ref{lem:aCYT}  (see also
\cite{FinoSaavedra26}),
such a structure would be almost CYT. By
Proposition~\ref{prop:ACYT-ASKT}, this excludes every space whose Lie algebra has a
noncompact simple ideal, so only $(\mathrm{SU}(3)\times\R)/\mathrm{SU}(2)$ and
$(\mathrm{SU}(2)\times\mathrm{SU}(2)\times  \R)/\mathrm U(1)$ remain. On the former, the
structures with nonzero totally skew-symmetric Nijenhuis tensor are those of case (b) of
Proposition~\ref{prop:special-classes-su(3)xr}(iii) which do not satisfy (a), for which a direct computation gives
$dT^B=-\frac{2|W_1|^2}{t^2N^2}\,e^{1234}\neq0$. 
On the latter space the invariant one-form $e^5$
is closed and coclosed on every compact
Clifford--Klein form, hence harmonic.
By Proposition \ref{prop:ACYT-ASKT} and the Bochner formula, it is
parallel, so $\iota_{(e^5)^\sharp}T^B=0$.
Using the structure equations and
$\pi_2=\sigma_2=0$, a direct computation gives
\[
dT^B\wedge e^{56}
=-\frac12 g(e_6,e_6)\,e^{123456}\neq0,
\]
contradicting $dT^B=0$.

\end{proof}

We now analyze each space of Theorem~\ref{thm: main} separately: we give its
structure equations in an adapted basis, describe the invariant $\mathrm{SU}(3)$-structures and
compute their intrinsic torsion. Recall that the intrinsic torsion forms are defined by
\begin{align*}
d\omega&=-\tfrac32\sigma_0\,\psi_++\tfrac32\pi_0\,\psi_-+\nu_1\wedge\omega+\nu_3,\\
d\psi_+&=\pi_0\,\omega^2+\pi_1\wedge\psi_+-\pi_2\wedge\omega,\qquad
d\psi_-=\sigma_0\,\omega^2+J\pi_1\wedge\psi_+-\sigma_2\wedge\omega.
\end{align*}
Wedging with $\omega$ gives $d\psi_+\wedge\omega=\pi_0\,\omega^3$,
$d\psi_-\wedge\omega=\sigma_0\,\omega^3$ and $\omega\wedge d\omega=\nu_1\wedge\omega^2$, which
determine $\pi_0$, $\sigma_0$ and $\nu_1$. The remaining components are obtained by comparing
coefficients.

\subsection{Invariant $\mathrm{SU}(3)$-structures on $\mathrm{U}(2,1)/\mathrm{SU}(2)$}

As in the proof of Theorem~\ref{thm: main}, $\mathfrak k=\langle e_1,e_3,e_4\rangle\subset
\mathfrak u(2,1)=\mathfrak{su}(2,1)\oplus\R e_9$. We take the basis
$\{e_5,e_6,e_7,e_8,e_1+2e_2,e_9,e_1,e_3,e_4\}$, still denoted by $\{e_1,\dots,e_9\}$,
adapted to the reductive decomposition $\mathfrak u(2,1)=\mathfrak m\oplus\mathfrak k$,
and its dual basis $\{e^1,\dots,e^9\}$. The exterior derivative of invariant forms on
$\mathfrak m$ is then determined by
\[	(de^1,\ldots,de^6)=\big(-3e^{25},\ 3e^{15},\ -3e^{45},\ 3e^{35},\ e^{12}+e^{34},\ 0\big),
\]
where we omit the terms involving $e^7,e^8,e^9$, which do not contribute.

To describe the invariant forms, for $a=(a_1,a_2,a_3)\in\mathbb{R}^3$ we set
\[
	\sigma_a=a_1\,(e^{12}+e^{34})+a_2\,(e^{13}-e^{24})+a_3\,(e^{14}+e^{23}).
\]
The map $a\mapsto\sigma_a$ is an isomorphism from $\mathbb{R}^3$ onto the space
of self-dual $2$-forms on $\langle e_1,\dots,e_4\rangle$, and
$\sigma_a\wedge\sigma_b=2\,\langle a,b\rangle\,e^{1234}$, where
$\langle\cdot,\cdot\rangle$ denotes the standard inner product on $\mathbb{R}^3$.
A generic $\mathfrak{k}$-invariant $2$-form $\omega$ and a generic
$\mathfrak{k}$-invariant $3$-form $\psi_+$ on $\mathfrak{m}$ are then given by
\[
	\omega=\sigma_v+v_4\,e^{56},
	\qquad
	\psi_+=\sigma_{W_1}\wedge e^5+\sigma_{W_2}\wedge e^6,
\]
where $v_4\in\mathbb{R}$ and $v=(v_1,v_2,v_3)$, $W_1=(w_1,w_2,w_3)$,
$W_2=(w_4,w_5,w_6)\in\mathbb{R}^3$.

A direct computation gives $\omega^3=6\,v_4\,|v|^2\,e^{123456}$ and
\[
	P(\psi_+)=-4\,|W_1\times W_2|^2,
\]
so $\omega$ is non-degenerate if and only if $v_4\neq0$ and $v\neq0$, and
$\psi_+$ is stable with $P(\psi_+)<0$ if and only if $W_1$ and $W_2$ are
linearly independent. Moreover, $\omega\wedge\psi_+=0$ if and only if
$\langle v,W_1\rangle=\langle v,W_2\rangle=0$, that is,
$v=t\,(W_1\times W_2)$ for some $t\neq0$. Writing $N=|W_1\times W_2|$, the normalization condition then gives
$v_4=1/(t^2N)$, and the induced metric is positive definite if and only if
$t<0$. Therefore, the pair $(\omega,\psi_+)$ defines an
$\mathrm{SU}(3)$-structure if and only if $W_1$ and $W_2$ are linearly
independent and
\[
	\omega=t\,\sigma_{W_1\times W_2}+\frac{1}{t^2N}\,e^{56}
	\qquad\text{for some } t<0.
\]
In this case,
\[
	\psi_+=\sigma_{W_1}\wedge e^5+\sigma_{W_2}\wedge e^6,\quad \text{and}\quad \psi_-=\frac1N\Big(\sigma_{W_1\times(W_1\times W_2)}\wedge e^5
	+\sigma_{W_2\times(W_1\times W_2)}\wedge e^6\Big) .
\]

We now compute their intrinsic torsion and determine the special classes that occur.

Using $de^5=e^{12}+e^{34}$, $de^6=0$ and
\[
d(e^{12}+e^{34})=0,\qquad d(e^{13}-e^{24})=6\,(e^{14}+e^{23})\wedge e^5,\qquad
d(e^{14}+e^{23})=-6\,(e^{13}-e^{24})\wedge e^5,
\]
we get
\begin{align*}
d\omega&=6t\Big((w_2w_4-w_1w_5)(e^{13}-e^{24})+(w_3w_4-w_1w_6)(e^{14}+e^{23})\Big)\wedge e^5
+\tfrac{1}{t^2N}\,(e^{12}+e^{34})\wedge e^6,\\
d\psi_+&=2w_1\,e^{1234}+6\Big(-w_6\,(e^{13}-e^{24})+w_5\,(e^{14}+e^{23})\Big)\wedge e^{56},\\
d\psi_-&=\tfrac2N\big(\langle W_1,W_2\rangle\,w_1-|W_1|^2\,w_4\big)\,e^{1234}\\
&\quad+\tfrac6N\Big(\big(\langle W_1,W_2\rangle w_6-|W_2|^2w_3\big)(e^{13}-e^{24})
+\big(|W_2|^2w_2-\langle W_1,W_2\rangle w_5\big)(e^{14}+e^{23})\Big)\wedge e^{56}.
\end{align*}
The invariant $1$-forms are spanned by $e^5,e^6$, and the invariant forms in
$[\![\Lambda^{1,1}_0]\!]$ are the multiples of
\[
\Phi=t^3N\,\sigma_{W_1\times W_2}-2\,e^{56}.
\]
We obtain
\begin{equation}\label{eq:torsion-u21}
\begin{aligned}
\pi_0&=\frac{1}{3t^2N^2}\Big(\big(1+6t^3N|W_2|^2\big)w_1-6t^3N\langle W_1,W_2\rangle\,w_4\Big),\\
\sigma_0&=\frac{1}{3t^2N^3}\Big(\langle W_1,W_2\rangle\,w_1-\big(|W_1|^2+6t^3N^3\big)w_4\Big),\\
\nu_1&=\frac{w_2w_6-w_3w_5}{t^3N^3}\,e^6,\\
\pi_1&=\frac{6(w_2w_6-w_3w_5)}{N^2}\Big(\langle W_1,W_2\rangle e^5+|W_2|^2e^6\Big),\\
\pi_2&=\frac{2}{3t^4N^3}\Big(\big(3t^3N|W_2|^2-1\big)w_1-3t^3N\langle W_1,W_2\rangle\,w_4\Big)\,\Phi,\\
\sigma_2&=\frac{2}{3t^4N^4}\Big(-\langle W_1,W_2\rangle\,w_1+\big(|W_1|^2-3t^3N^3\big)w_4\Big)\,\Phi.
\end{aligned}
\end{equation}

\begin{prop}\label{prop:u21-classes}
Let $(\omega,\psi_+)$ be an invariant $\mathrm{SU}(3)$-structure on
$\mathrm{U}(2,1)/\mathrm{SU}(2)$, given by linearly independent $W_1,W_2\in\R^3$ and
$t<0$. Then:
\begin{enumerate}[label=(\roman*)]
\item It is half-flat if and only if $w_1=w_5=w_6=0$, and it is never co-coupled.
\item It is never quasi-K\"ahler. In particular, it is never coupled.
\item $J$ is integrable if and only if $\pi_2=\sigma_2=0$, if and only if $w_1=w_4=0$. In
particular, the Nijenhuis tensor is totally skew-symmetric only when it vanishes.
\item Every integrable structure is locally conformally K\"ahler, and none of them is
balanced, SKT or CYT.
\end{enumerate}
\end{prop}

\begin{proof}
(i) A direct computation gives
$d(\omega^2)=\frac{4(w_2w_6-w_3w_5)}{tN}\,e^{12346}$, and $d\psi_+=0$ if and only if
$w_1=w_5=w_6=0$, in which case $d(\omega^2)=0$. For these structures,
\eqref{eq:torsion-u21} gives
$\sigma_2=\frac{2w_4(|W_1|^2-3t^3N^3)}{3t^4N^4}\,\Phi\neq0$, since $w_4\neq0$ and $t<0$.

(ii) Suppose that $\nu_1=\nu_3=0$, i.e.\
$d\omega=-\frac32\sigma_0\psi_++\frac32\pi_0\psi_-$. Comparing the components along $e^5$
and $e^6$ and taking inner products with $W_1$ and $W_2$, we get
\begin{align*}
6t\big(|W_1|^2w_4-\langle W_1,W_2\rangle w_1\big)&=-\tfrac32|W_1|^2\,\sigma_0, &
\tfrac{1}{t^2N}\,w_1&=-\tfrac32\langle W_1,W_2\rangle\,\sigma_0+\tfrac32N\,\pi_0,\\
6t\big(\langle W_1,W_2\rangle w_4-|W_2|^2w_1\big)&=-\tfrac32\langle W_1,W_2\rangle\,\sigma_0-\tfrac32N\,\pi_0, &
\tfrac{1}{t^2N}\,w_4&=-\tfrac32|W_2|^2\,\sigma_0.
\end{align*}
Substituting $w_1$ and $w_4$ from the last two equations into the first two, we obtain a
homogeneous linear system in $(\sigma_0,\pi_0)$ with determinant
$\tfrac94\big(N|W_1|^2-12t^3N^4+36t^6N^5|W_2|^2\big)>0$. Hence $\sigma_0=\pi_0=0$ and
$d\omega=0$, which is impossible by Lemma~\ref{lem:nosymplectic-cocycle}.

(iii) By \eqref{eq:torsion-u21}, the conditions $\pi_2=\sigma_2=0$ form a homogeneous
linear system in $(w_1,w_4)$ whose determinant
equals $-\big(|W_1|^2-6t^3N^3+9t^6N^4|W_2|^2\big)<0$, so $w_1=w_4=0$. Conversely, in that case
$\pi_0=\sigma_0=\pi_2=\sigma_2=0$.

(iv) If $w_1=w_4=0$, then $W_1\times W_2=(w_2w_6-w_3w_5,0,0)$, so
$N^2=(w_2w_6-w_3w_5)^2$ and $\omega=t(w_2w_6-w_3w_5)(e^{12}+e^{34})+\frac{1}{t^2N}e^{56}$.
Moreover, the term of $d\omega$ along $e^5$ vanishes, and hence
\[
d\omega=\tfrac{1}{t^2N}\,(e^{12}+e^{34})\wedge e^6=\nu_1\wedge\omega ,
\]
with $\nu_1$ closed, since $de^6=0$. Hence the structure is locally conformally K\"ahler, and
it is not balanced, since a balanced locally conformally K\"ahler structure is K\"ahler and
$d\omega\neq0$. Since $\pi_0=\sigma_0=0$ and $\nu_3=0$, we have $T^B=J\nu_1\wedge\omega$, and
a direct computation gives $dT^B=\frac{2|W_1|^2}{t^2N^2}\,e^{1234}\neq0$. Finally,
$\delta\nu_1=\delta\pi_1=0$, since $*\nu_1$ and $*\pi_1$ are invariant $5$-forms, which are
closed. Hence, by Theorem~\ref{thm:FF-rhoB},
\[
(\rho^B)_0=-\tfrac43|\nu_1|^2+\tfrac23\,g(\pi_1,\nu_1)
=-\frac{4\big(|W_1|^2-3t^3N^3\big)}{3t^4N^4}<0 .
\qedhere
\]
\end{proof}

\medskip
\subsection{Invariant $\mathrm{SU}(3)$-structures on
$\big(\mathrm{SU}(3)\times\R\big)/\mathrm{SU}(2)$}

{\sloppy
As in the proof of Theorem~\ref{thm: main}, $\mathfrak k=\langle e_1,e_2,e_7\rangle\subset
\mathfrak{su}(3)\oplus\R e_9$. We take the basis
$\{e_3,e_4,e_5,-e_6,e_7+2e_8,e_9,e_1,e_2,e_7\}$, still denoted by $\{e_1,\dots,e_9\}$,
adapted to the reductive decomposition $\mathfrak{su}(3)\oplus\R=\mathfrak m\oplus\mathfrak k$,
and its dual basis $\{e^1,\dots,e^9\}$. The exterior derivative of invariant forms on
$\mathfrak m$ is then determined by
\par}
\[
	(de^1,\ldots,de^6)=\big(3e^{25},\ -3e^{15},\ -3e^{45},\ 3e^{35},\ e^{12}-e^{34},\ 0\big),
\]
where we omit the terms involving $e^7,e^8,e^9$, which do not contribute.

Now we set $\sigma_a=a_1(e^{12}-e^{34})+a_2(e^{13}+e^{24})+a_3(e^{23}-e^{14})$ for
$a\in\R^3$, so that $\sigma_a\wedge\sigma_b=-2\langle a,b\rangle e^{1234}$. As in the previous
case, the invariant $\mathrm{SU}(3)$-structures are given by linearly independent
$W_1=(w_1,w_2,w_3)$, $W_2=(w_4,w_5,w_6)\in\R^3$ and $t>0$ as
\[
\omega=t\,\sigma_{W_1\times W_2}-\frac{1}{t^2N}\,e^{56},\qquad
\psi_+=\sigma_{W_1}\wedge e^5+\sigma_{W_2}\wedge e^6,
\]
with $N=|W_1\times W_2|$, and
$\psi_-=\frac1N\big(\sigma_{(W_1\times W_2)\times W_1}\wedge e^5
+\sigma_{(W_1\times W_2)\times W_2}\wedge e^6\big)$.

Using $de^5=e^{12}-e^{34}$, $de^6=0$ and
\[
d(e^{12}-e^{34})=0,\qquad d(e^{13}+e^{24})=-6\,(e^{23}-e^{14})\wedge e^5,\qquad
d(e^{23}-e^{14})=6\,(e^{13}+e^{24})\wedge e^5,
\]
we get
\begin{align*}
d\omega&=-6t\Big((w_2w_4-w_1w_5)(e^{13}+e^{24})+(w_3w_4-w_1w_6)(e^{23}-e^{14})\Big)\wedge e^5
-\tfrac{1}{t^2N}\,(e^{12}-e^{34})\wedge e^6,\\
d\psi_+&=-2w_1\,e^{1234}+6\Big(w_6\,(e^{13}+e^{24})-w_5\,(e^{23}-e^{14})\Big)\wedge e^{56},\\
d\psi_-&=\tfrac2N\big(\langle W_1,W_2\rangle\,w_1-|W_1|^2\,w_4\big)\,e^{1234}\\
&\quad+\tfrac6N\Big(\big(\langle W_1,W_2\rangle w_6-|W_2|^2w_3\big)(e^{13}+e^{24})
+\big(|W_2|^2w_2-\langle W_1,W_2\rangle w_5\big)(e^{23}-e^{14})\Big)\wedge e^{56}.
\end{align*}
The invariant $1$-forms are spanned by $e^5,e^6$, and the invariant forms in
$[\![\Lambda^{1,1}_0]\!]$ are the multiples of
\[
\Phi=\sigma_{W_1\times W_2}+\frac{2}{t^3N}\,e^{56}.
\]
We obtain
\begin{equation}\label{eq:torsion-su3}
\begin{aligned}
\pi_0&=\frac{1}{3t^2N^2}\Big(\big(1+6t^3N|W_2|^2\big)w_1-6t^3N\langle W_1,W_2\rangle\,w_4\Big),\\
\sigma_0&=\frac{1}{3t^2N^3}\Big(-\langle W_1,W_2\rangle\,w_1+\big(|W_1|^2+6t^3N^3\big)w_4\Big),\\
\nu_1&=-\frac{w_2w_6-w_3w_5}{t^3N^3}\,e^6,\\
\pi_1&=-\frac{6(w_2w_6-w_3w_5)}{N^2}\Big(\langle W_1,W_2\rangle e^5+|W_2|^2e^6\Big),\\
\pi_2&=\frac{2}{3tN^2}\Big(\big(3t^3N|W_2|^2-1\big)w_1-3t^3N\langle W_1,W_2\rangle\,w_4\Big)\,\Phi,\\
\sigma_2&=\frac{2}{3tN^3}\Big(\langle W_1,W_2\rangle\,w_1-\big(|W_1|^2-3t^3N^3\big)w_4\Big)\,\Phi.
\end{aligned}
\end{equation}

\begin{prop}\label{prop:special-classes-su(3)xr}
Let $(\omega,\psi_+)$ be an invariant $\mathrm{SU}(3)$-structure on
$\big(\mathrm{SU}(3)\times\R\big)/\mathrm{SU}(2)$, given by linearly independent
$W_1,W_2\in\R^3$ and $t>0$. Then:
\begin{enumerate}[label=(\roman*)]
\item It is half-flat if and only if $W_1=(0,w_2,w_3)$ and $W_2=(w_4,0,0)$. It is
co-coupled if and only if moreover $3t^3|W_1|\,|w_4|^3=1$, and then
$d\psi_-=3t\,w_4\,\omega^2$.
\item It is quasi-K\"ahler if and only if $w_2w_6-w_3w_5=0$, $\langle W_1,W_2\rangle=0$ and
$6t^3|W_1|\,|W_2|^3=1$. It is coupled if and only if it is half-flat and
$6t^3|W_1|\,|w_4|^3=1$, and then $d\omega=-6t\,w_4\,\psi_+$.
\item The Nijenhuis tensor is totally skew-symmetric if and only if either
\begin{enumerate}[label=(\alph*)]
\item $w_1=w_4=0$, or
\item $\langle W_1,W_2\rangle=0$ and $3t^3|W_1|\,|W_2|^3=1$.
\end{enumerate}
$J$ is integrable exactly in case (a). The remaining structures of case (b) are almost
CYT.
\item Every Hermitian $\mathrm{SU}(3)$-structure is locally conformally K\"ahler, and neither balanced
nor SKT. It is CYT if and only if $3t^3N^3=|W_1|^2$.
\end{enumerate}
\end{prop}

\begin{proof}
(i) By the expression of $d\psi_+$, we have $d\psi_+=0$ if and only if $w_1=w_5=w_6=0$, that is,
$W_1=(0,w_2,w_3)$ and $W_2=(w_4,0,0)$. In this case $\nu_1=0$, so $d(\omega^2)=2\nu_1\wedge\omega^2=0$.
For these structures $N=|W_1|\,|w_4|$, and \eqref{eq:torsion-su3} gives $\pi_1=0$ and
$\sigma_2=2w_4\big(t^2-\frac{|W_1|^2}{3tN^3}\big)\Phi$, so $\sigma_2=0$ if and only if
$3t^3|W_1|\,|w_4|^3=1$, and then $\sigma_0=3t\,w_4$.

(ii) Since $d\omega\neq0$, the structure is quasi-K\"ahler if and only if
$d\omega=-\frac32\sigma_0\psi_++\frac32\pi_0\psi_-$ for some $(\sigma_0,\pi_0)\neq(0,0)$. We compare the components along $e^5$ and
$e^6$ and take inner products with $W_1$, $W_2$ and $W_1\times W_2$. The component along $e^6$
paired with $W_1\times W_2$ gives $w_2w_6-w_3w_5=0$. The remaining equations determine
$w_1$ and $w_4$ in terms of $(\sigma_0,\pi_0)$, and leave a homogeneous linear system in
$(\sigma_0,\pi_0)$ whose determinant is a nonzero multiple of
\[
|W_1|^2-12t^3N^3+36t^6N^4|W_2|^2
=\frac{1}{|W_2|^2}\Big(N^2\big(6t^3N|W_2|^2-1\big)^2+\langle W_1,W_2\rangle^2\Big).
\]
It vanishes if and only if $\langle W_1,W_2\rangle=0$ and $6t^3N|W_2|^2=1$, that is, since then
$N=|W_1||W_2|$, if and only if $\langle W_1,W_2\rangle=0$ and $6t^3|W_1|\,|W_2|^3=1$. In this
case all the coefficients of the system vanish, so all the equations hold with $\sigma_0,\pi_0$
given by \eqref{eq:torsion-su3}. In particular $\pi_0=\frac{2w_1}{3t^2N^2}$, so the structure
is coupled if and only if moreover $w_1=0$. Then the component along $e^6$ gives
$W_2=(w_4,0,0)$, so the structure is half-flat, and $d\omega=-\frac32\sigma_0\psi_+=-6t\,w_4\,\psi_+$.

(iii) By \eqref{eq:torsion-su3}, $\pi_2=\sigma_2=0$ is a homogeneous linear system in
$(w_1,w_4)$ whose determinant equals
\[
|W_1|^2-6t^3N^3+9t^6N^4|W_2|^2
=\frac{1}{|W_2|^2}\Big(N^2\big(3t^3N|W_2|^2-1\big)^2+\langle W_1,W_2\rangle^2\Big).
\]
If $\langle W_1,W_2\rangle\neq0$ or $3t^3N|W_2|^2\neq1$, the determinant is nonzero, so
$w_1=w_4=0$, which is case (a). Otherwise $\langle W_1,W_2\rangle=0$, so $N=|W_1||W_2|$ and $3t^3|W_1|\,|W_2|^3=1$, which is
case (b); then all the coefficients of the system vanish, so $\pi_2=\sigma_2=0$. In the same way,
$\pi_0=\sigma_0=0$ is a linear system in $(w_1,w_4)$ with determinant
$|W_1|^2+12t^3N^3+36t^6N^4|W_2|^2>0$, so it holds exactly when $w_1=w_4=0$. Hence $J$ is
integrable exactly in case (a). The last claim follows from Lemma~\ref{lem:aCYT}.

(iv) As in Proposition~\ref{prop:u21-classes}(iv), now with
$d\omega=-\frac{1}{t^2N}(e^{12}-e^{34})\wedge e^6=\nu_1\wedge\omega$ and
$dT^B=-\frac{2|W_1|^2}{t^2N^2}\,e^{1234}\neq0$. Since $d\nu_1=0$ and $\pi_0=\sigma_0=0$,
Theorem~\ref{thm:FF-rhoB} shows that the component of $\rho^B$ in $[\![\Lambda^{2,0}]\!]$
vanishes, and a direct computation gives
\[
(\rho^B)_0=\frac{4}{tN}\Big(1-\frac{|W_1|^2}{3t^3N^3}\Big),\qquad
\pi^2_8(\rho^B)=\frac{2}{N}\Big(1-\frac{|W_1|^2}{3t^3N^3}\Big)\Phi .
\qedhere
\]
\end{proof}

\subsection{Invariant $\mathrm{SU}(3)$-structures on $\mathrm{SO}(4,1)/\mathrm{U}(2)$}\label{subsec:so41} 

As in the proof of Theorem~\ref{thm: main},
$\mathfrak k=\langle e_2+\tfrac12(e_5+e_8),\,e_3+\tfrac12(e_6+e_9),\,e_4,\,e_7+e_{10}\rangle
\subset\mathfrak{so}(4,1)$. We take the basis
\[
\big\{e_5-e_8,\ e_9-e_6,\ e_7-e_{10},\ -2e_1,\ e_2-\tfrac12(e_5+e_8),\ e_3-\tfrac12(e_6+e_9),\
e_2+\tfrac12(e_5+e_8),\ e_3+\tfrac12(e_6+e_9),\ e_4,\ e_7+e_{10}\big\},
\]
still denoted by $\{e_1,\dots,e_{10}\}$, adapted to the reductive decomposition
$\mathfrak{so}(4,1)=\mathfrak m\oplus\mathfrak k$, and its dual basis $\{e^1,\dots,e^{10}\}$.
The exterior derivative of invariant forms on $\mathfrak m$ is then determined by
\[
(de^1,\dots,de^6)=\big(e^{36}+e^{45},\ e^{35}-e^{46},\ -e^{16}-e^{25},\ -e^{15}+e^{26},\
-2(e^{14}+e^{23}),\ 2(-e^{13}+e^{24})\big),
\]
where we omit the terms involving $e^7,\dots,e^{10}$, which do not contribute.

There are no nonzero invariant $1$-forms. The invariant $2$-forms are spanned by
$e^{12}+e^{34}$ and $e^{56}$, and the invariant $3$-forms by the real and imaginary parts of
$\Psi_0=(e^1+ie^2)\wedge(e^3+ie^4)\wedge(e^5+ie^6)$,
that is,
\[
\mathrm{Re}\,\Psi_0=e^{135}-e^{146}-e^{236}-e^{245},\qquad
\mathrm{Im}\,\Psi_0=e^{136}+e^{145}+e^{235}-e^{246}.
\]
A straightforward computation shows that the invariant $\mathrm{SU}(3)$-structures are
exactly
\begin{equation}\label{eq:SO41structures}
\omega=r\,(e^{12}+e^{34})+\frac{|z|^2}{r^2}\,e^{56},\qquad
\psi_++i\psi_-=z\,\Psi_0,\qquad r>0,\ z=w_1+iw_2\in\mathbb{C}^*.
\end{equation}

We have $d(e^{12}+e^{34})=-2\,\mathrm{Re}\,\Psi_0$, $de^{56}=2\,\mathrm{Re}\,\Psi_0$,
$d(\mathrm{Re}\,\Psi_0)=0$ and $d(\mathrm{Im}\,\Psi_0)=4\,(e^{1256}+e^{3456}-2e^{1234})$, so
\[
d\omega=\frac{2(|z|^2-r^3)}{r^2}\,\mathrm{Re}\,\Psi_0,\qquad
d\psi_+=4w_2\,(2e^{1234}-e^{1256}-e^{3456}),\quad
d\psi_-=-4w_1\,(2e^{1234}-e^{1256}-e^{3456}).
\]
Since there are no invariant $1$-forms, $\nu_1=\pi_1=0$, and since the invariant $3$-forms
are spanned by $\psi_\pm$, $\nu_3=0$. The invariant forms in $[\![\Lambda^{1,1}_0]\!]$ are the
multiples of
\[
\Phi=e^{12}+e^{34}-\frac{2|z|^2}{r^3}\,e^{56},
\]
and we obtain
\begin{equation}\label{eq:torsion-so41}
\begin{aligned}
\pi_0&=\frac{4w_2(|z|^2-r^3)}{3r^2|z|^2}, &
\sigma_0&=-\frac{4w_1(|z|^2-r^3)}{3r^2|z|^2},\\
\pi_2&=-\frac{4w_2(r^3+2|z|^2)}{3r|z|^2}\,\Phi, &
\sigma_2&=\frac{4w_1(r^3+2|z|^2)}{3r|z|^2}\,\Phi.
\end{aligned}
\end{equation}

\begin{prop}\label{prop:so41-classes}
Let $(\omega,\psi_+)$ be an invariant $\mathrm{SU}(3)$-structure on
$\mathrm{SO}(4,1)/\mathrm{U}(2)$, given by \eqref{eq:SO41structures} with $r>0$ and
$z=w_1+iw_2\in\mathbb C^*$. Then:
\begin{enumerate}[label=(\roman*)]
\item It is always quasi-K\"ahler, and it is generalized Calabi--Yau if and only if
$|z|^2=r^3$.
\item It is half-flat if and only if $w_2=0$. In that case it is symplectic half-flat if
$w_1^2=r^3$, and coupled otherwise, with $d\omega=\frac{2(w_1^2-r^3)}{r^2w_1}\,\psi_+$.
\item It is never co-coupled.
\item The Nijenhuis tensor is never totally skew-symmetric. In particular, there are no
invariant Hermitian $\mathrm{SU}(3)$-structures.
\end{enumerate}
\end{prop}

\begin{proof}
All the claims follow directly from the expressions of $d\omega$, $d\psi_\pm$ and
\eqref{eq:torsion-so41}, using that $\psi_+=w_1\,\mathrm{Re}\,\Psi_0$ when $w_2=0$.
\end{proof}

\subsection{Invariant $\mathrm{SU}(3)$-structures on $\mathrm{SU}(2,1)/\mathbb T^2$}\label{subsec:su21}

As in the proof of Theorem~\ref{thm: main}, $\mathfrak k=\langle e_1,e_2\rangle\subset
\mathfrak{su}(2,1)$. We take the basis $\{e_3,-e_4,e_5,e_6,e_7,-e_8,e_1,e_2\}$, still denoted
by $\{e_1,\dots,e_8\}$, adapted to the reductive decomposition
$\mathfrak{su}(2,1)=\mathfrak m\oplus\mathfrak k$, and its dual basis $\{e^1,\dots,e^8\}$.
The exterior derivative of invariant forms on $\mathfrak m$ is then determined by
\[
(de^1,\dots,de^6)=\big(-e^{35}+e^{46},\ e^{36}+e^{45},\ -e^{15}+e^{26},\
e^{16}+e^{25},\ e^{13}-e^{24},\ -e^{14}-e^{23}\big),
\]
where we omit the terms involving $e^7,e^8$, which do not contribute.

There are no nonzero invariant $1$-forms. The invariant $2$-forms are spanned by
$e^{12}$, $e^{34}$, $e^{56}$, and the invariant $3$-forms by the real and imaginary parts of
\[
\Psi_0=(e^1+ie^2)\wedge(e^3+ie^4)\wedge(e^5+ie^6),
\]
that is,
\[
\mathrm{Re}\,\Psi_0=e^{135}-e^{146}-e^{236}-e^{245},\qquad
\mathrm{Im}\,\Psi_0=e^{136}+e^{145}+e^{235}-e^{246}.
\]
A straightforward computation shows that the invariant $\mathrm{SU}(3)$-structures are
exactly
\begin{equation}\label{eq:SU21structures}
\omega=a\,e^{12}+b\,e^{34}+\frac{|z|^2}{ab}\,e^{56},\qquad
\psi_++i\psi_-=z\,\Psi_0,\qquad a,b>0,\ z=w_1+iw_2\in\mathbb C^*.
\end{equation}

We have $de^{12}=-\mathrm{Im}\,\Psi_0$, $de^{34}=de^{56}=\mathrm{Im}\,\Psi_0$,
$d(\mathrm{Im}\,\Psi_0)=0$ and $d(\mathrm{Re}\,\Psi_0)=4\,(e^{1234}+e^{1256}-e^{3456})$, so
\[
d\omega=\frac{|z|^2+ab(b-a)}{ab}\,\mathrm{Im}\,\Psi_0,\qquad
d\psi_+=4w_1\,(e^{1234}+e^{1256}-e^{3456}),\quad
d\psi_-=4w_2\,(e^{1234}+e^{1256}-e^{3456}).
\]
Since there are no invariant $1$-forms, $\nu_1=\pi_1=0$, and since the invariant $3$-forms
are spanned by $\psi_\pm$, $\nu_3=0$. Moreover,
\begin{equation}\label{eq:torsion-su21}
\begin{aligned}
\pi_0&=\frac{2w_1\big(|z|^2+ab(b-a)\big)}{3ab|z|^2}, &
\sigma_0&=\frac{2w_2\big(|z|^2+ab(b-a)\big)}{3ab|z|^2},\\
\pi_2&=\frac43\,w_1\,\Phi, & \sigma_2&=\frac43\,w_2\,\Phi,
\end{aligned}
\end{equation}
where
\[
\Phi=-\frac{2a^2b+ab^2+|z|^2}{b|z|^2}\,e^{12}+\frac{a^2b+2ab^2-|z|^2}{a|z|^2}\,e^{34}
+\frac{a^2b-ab^2+2|z|^2}{a^2b^2}\,e^{56}\in[\![\Lambda^{1,1}_0]\!]
\]
is nonzero.

\begin{prop}\label{prop:su21-classes}
Let $(\omega,\psi_+)$ be an invariant $\mathrm{SU}(3)$-structure on
$\mathrm{SU}(2,1)/\mathbb T^2$, given by \eqref{eq:SU21structures}. Then:
\begin{enumerate}[label=(\roman*)]
\item It is always quasi-K\"ahler, and it is generalized Calabi--Yau if and only if
$|z|^2=ab(a-b)$.
\item It is half-flat if and only if $w_1=0$. In that case it is symplectic half-flat if
$w_2^2=ab(a-b)$, and coupled otherwise, with
$d\omega=\frac{ab(a-b)-w_2^2}{ab\,w_2}\,\psi_+$.
\item It is never co-coupled.
\item Its Nijenhuis tensor  is never totally skew-symmetric. In particular, there are no
invariant Hermitian $\mathrm{SU}(3)$-structures.
\end{enumerate}
\end{prop}

\begin{proof}
All the claims follow directly from the expressions of $d\omega$, $d\psi_\pm$ and
\eqref{eq:torsion-su21}, using that $\Phi\neq0$ and that $\psi_+=-w_2\,\mathrm{Im}\,\Psi_0$
when $w_1=0$.
\end{proof}

\subsection{Homogeneous spaces with $\mathrm{U}(1)$-isotropy}

As in the proof of Theorem~\ref{thm: main}, in the four spaces with $\mathrm U(1)$-isotropy
$\mathfrak k$ is spanned by $e_6$, $e_1-e_3+e_4-e_6$, $2e_1+e_4-e_6$ and $e_1+e_4$,
respectively, in the bases of Table~\ref{table 1} extended by a central $e_7$. In all four
cases we take a basis $\{e_1,\dots,e_6\}$ of $\mathfrak m$ (see below) in which the generator
of $\mathfrak k$ acts as a multiple of
$e_1\mapsto e_2$, $e_2\mapsto-e_1$, $e_3\mapsto e_4$, $e_4\mapsto-e_3$, $e_5,e_6\mapsto0$.
The computations below do not depend on whether $Z=\R$ or $Z=\mathrm U(1)$.

To describe the invariant forms, for $p\in\R^4$ we set
\[
\beta_p=p_1\,e^{12}+p_2\,(e^{13}+e^{24})+p_3\,(e^{23}-e^{14})+p_4\,e^{34},
\]
so that $\beta_p\wedge\beta_q=B(p,q)\,e^{1234}$, where
\[
B(p,q)=p_1q_4+p_4q_1-2p_2q_2-2p_3q_3
\]
has signature $(1,3)$. The invariant $1$-forms are spanned by $e^5,e^6$, and a generic
$\mathfrak k$-invariant $2$-form $\omega$ and a generic $\mathfrak k$-invariant $3$-form
$\psi_+$ on $\mathfrak m$ are given by
\[
\omega=\beta_v+v_5\,e^{56},\qquad \psi_+=\beta_x\wedge e^5+\beta_y\wedge e^6,
\]
where $v\in\R^4$, $v_5\in\R$, $x=(w_1,\dots,w_4)$ and $y=(w_5,\dots,w_8)$.

A direct computation gives $\omega^3=3v_5B(v,v)\,e^{123456}$, and $\psi_+$ is stable with
$P(\psi_+)<0$ if and only if $G:=B(x,x)B(y,y)-B(x,y)^2>0$. Moreover,
$\omega\wedge\psi_+=0$ if and only if $B(v,x)=B(v,y)=0$, and
$\psi_+\wedge\psi_-=2\sqrt G\,e^{123456}$. Therefore, the pair $(\omega,\psi_+)$ defines an
$\mathrm{SU}(3)$-structure if and only if
\begin{equation}\label{eq:SO31conditions}
B(v,x)=B(v,y)=0,\quad G>0,\quad B(v,v)<0,\quad
\det\begin{pmatrix} v\\ x\\ y\\ 0\ 0\ 0\ 1\end{pmatrix}>0,\quad
v_5=\frac{\sqrt G}{B(v,v)}.
\end{equation}
In this case,
\begin{equation} \label{eq:tilde-xy}
\psi_-=\beta_{\tilde x}\wedge e^5+\beta_{\tilde y}\wedge e^6,\qquad
\tilde x=\tfrac{B(x,y)x-B(x,x)y}{\sqrt G},\qquad
\tilde y=\tfrac{B(y,y)x-B(x,y)y}{\sqrt G}.
\end{equation}
For instance, $v=(0,0,1,0)$, $x=(1,0,0,-1)$, $y=(0,1,0,0)$ and $v_5=-1$ satisfy
\eqref{eq:SO31conditions}.

Since $B$ has signature $(1,3)$ and $G>0$, $B$ is negative definite on
$\mathrm{span}(x,y)$. In particular $B(x,x),B(y,y)<0$, and $v_5<0$. We denote by $n$ a
nonzero vector $B$-orthogonal to $v,x,y$.

We will use that $\omega^2=B(v,v)\,e^{1234}+2v_5\,\beta_v\wedge e^{56}$. Since $\pi_1$ is a
combination of $e^5$ and $e^6$, we have $\pi_2=0$ if and only if $d\psi_+$ is a combination
of $\omega^2$, $e^5\wedge\psi_+=\beta_y\wedge e^{56}$ and $e^6\wedge\psi_+=-\beta_x\wedge e^{56}$.
Similarly, $\sigma_2=0$ if and only if $d\psi_-$ is a combination of $\omega^2$,
$\beta_{\tilde y}\wedge e^{56}$ and $\beta_{\tilde x}\wedge e^{56}$.

\subsubsection{$(\mathrm{SO}(3,1)\times Z)/\mathrm U(1)$}

As in the proof of Theorem~\ref{thm: main}, $\mathfrak k=\langle e_6\rangle$. We consider the basis
\[
\{e_1,e_2,-e_5,e_4,e_3,e_7,e_6\},
\]
still denoted by $\{e_1,\dots,e_7\}$, adapted to the
reductive decomposition, and its dual basis $\{e^1,\dots,e^7\}$. The exterior derivative of
invariant forms on $\mathfrak m$ is then determined by
\[
(de^1,\dots,de^6)=
\big(-e^{35},\ -e^{45},\ -e^{15},\ -e^{25},\ -(e^{13}+e^{24}),\ 0\big),
\]
where we omit the terms involving $e^7$, which do not contribute. Hence
\begin{align*}
d\omega&=-\Big(2v_3\,(e^{12}+e^{34})+(v_1+v_4)\,(e^{23}-e^{14})\Big)\wedge e^5
-v_5\,(e^{13}+e^{24})\wedge e^6,\\
d\psi_+&=2w_2\,e^{1234}-\Big(2w_7\,(e^{12}+e^{34})+(w_5+w_8)\,(e^{23}-e^{14})\Big)\wedge e^{56},
\end{align*}
and $d(\omega^2)=4v_2v_5\,e^{12346}$. Note that 
$d\psi_-$ is obtained by replacing $x,y$ with $\tilde x,\tilde y$.

\begin{prop}\label{prop:so31-classes}
Let $(\omega,\psi_+)$ be an invariant $\mathrm{SU}(3)$-structure on
$(\mathrm{SO}(3,1)\times Z)/\mathrm U(1)$. Then:
\begin{enumerate}[label=(\roman*)]
\item It is half-flat if and only if $v_2=w_2=w_7=w_5+w_8=0$. Co-coupled structures exist.
\item Quasi-K\"ahler structures exist, both coupled and non-coupled.
\item $J$ is never integrable. In particular, there are no invariant Hermitian
$\mathrm{SU}(3)$-structures. $\mathrm{SU}(3)$-structures with nonzero totally skew-symmetric Nijenhuis tensor
exist, and they are almost CYT.
\end{enumerate}
\end{prop}

\begin{proof}
All the existence claims follow from the examples in Table~\ref{tab:SO31examples}, and the
almost CYT claim from Lemma~\ref{lem:aCYT}. The characterization of half-flat structures in
(i) follows from the expressions of $d\psi_+$ and $d(\omega^2)$. It remains to show that $J$ is
never integrable.

Suppose that $J$ is integrable, so that $\pi_0=\sigma_0=\pi_2=\sigma_2=0$. Then
$d\psi_+$ and $d\psi_-$ are combinations of $\beta_x\wedge e^{56}$ and $\beta_y\wedge e^{56}$.
The components along $e^{1234}$ give $w_2=0$ and
$\tilde x_2=-\frac{B(x,x)w_6}{\sqrt G}=0$, so $w_6=0$, since $G>0$ forces $B(x,x)\neq0$.
For $p\in\R^4$ write $L(p)=(-2p_3,\,0,\,-(p_1+p_4),\,-2p_3)$, which is linear in $p$. The
components along $e^{56}$ give $L(y),L(\tilde y)\in\mathrm{span}(x,y)$, and since
$B(y,y)\neq0$, also $L(x)\in\mathrm{span}(x,y)$. Thus
\[
L(x)=(-2w_3,0,-(w_1+w_4),-2w_3)=\gamma x+\delta y,\qquad
L(y)=(-2w_7,0,-(w_5+w_8),-2w_7)=\alpha x+\beta y
\]
for some $\alpha,\beta,\gamma,\delta\in\R$.

If $(1,0,0,-1)\notin\mathrm{span}(x,y)$, the matrix
$\big(\begin{smallmatrix}\gamma&\delta\\ \alpha&\beta\end{smallmatrix}\big)$ is invertible,
since $L(p)=0$ with $p_2=0$ means that $p$ is a multiple of $(1,0,0,-1)$. Comparing the first
and last entries gives $\gamma(w_1-w_4)+\delta(w_5-w_8)=\alpha(w_1-w_4)+\beta(w_5-w_8)=0$,
so $w_1=w_4$ and $w_5=w_8$. Then $G=-4(w_1w_7-w_3w_5)^2\le0$, a contradiction.

If $(1,0,0,-1)\in\mathrm{span}(x,y)$, complete it to a basis $\{(1,0,0,-1),r\}$ of
$\mathrm{span}(x,y)$. Since $r_2=0$, the vector $q=r+\frac{r_4-r_1}{2}(1,0,0,-1)$ is of the
form $q=(a,0,c,a)$, and $\mathrm{span}(x,y)=\mathrm{span}\big((1,0,0,-1),q\big)$. Then
$L(q)=(-2c,0,-2a,-2c)\in\mathrm{span}(x,y)$. Since its first and last entries coincide, it has
no component along $(1,0,0,-1)$, so $L(q)=\mu q$. Hence $-2c=\mu a$ and $-2a=\mu c$, which
gives $c=\mp a$. Then $B(q,q)=B\big(q,(1,0,0,-1)\big)=0$, so $G=0$, a contradiction.
\end{proof}

\begin{table}[h]
\centering
\renewcommand{\arraystretch}{1.3}
\begin{tabular}{|c|c|c|c|c|}
\hline
class & $v$ & $v_5$ & $x$ & $y$ \\
\hline
coupled & $(2,0,0,-1)$ & $-1$ & $(0,0,-\sqrt2,0)$ & $(0,\sqrt2,0,0)$ \\
quasi-K\"ahler & $(2,0,0,-1)$ & $-1$ & $(0,1,-1,0)$ & $(0,1,1,0)$ \\
co-coupled & $(0,0,1,0)$ & $-1$ & $(1+\sqrt2,0,0,1-\sqrt2)$ & $(0,1,0,0)$ \\
almost CYT & $(0,0,1,0)$ & $-\tfrac{\sqrt3}{2}$ & $(\sqrt3,0,0,-\tfrac{\sqrt3}{4})$ & $(0,1,0,0)$ \\
\hline
\end{tabular}
\caption{Examples of special invariant $\mathrm{SU}(3)$-structures on
$(\mathrm{SO}(3,1)\times Z)/\mathrm U(1)$. The quasi-K\"ahler example satisfies
$d\omega=\tfrac12(\psi_+-\psi_-)$, so it is not coupled.}
\label{tab:SO31examples}
\end{table}


\subsubsection{The families with $\mathrm{SL}(2,\R)$ or $\mathrm{SU}(2)$ factors}\label{subsec:T}  

For the remaining three families we use the following bases, in the notation of
Table~\ref{table 1}, with a central $e_7$:
\begin{itemize}
\item for $\mathfrak{sl}(2,\R)\oplus\mathfrak{sl}(2,\R)\oplus\R$,
$\mathfrak k=\langle e_1-e_3+e_4-e_6\rangle$ and
$\mathfrak m=\langle 2e_2,\,e_1+e_3,\,2e_5,\,e_4+e_6,\,e_7,\,e_1-e_3-e_4+e_6\rangle$;
\item for $\mathfrak{su}(2)\oplus\mathfrak{sl}(2,\R)\oplus\R$,
$\mathfrak k=\langle 2e_1+e_4-e_6\rangle$ and
$\mathfrak m=\langle 2e_2,\,2e_3,\,2e_5,\,e_4+e_6,\,e_7,\,2e_1-e_4+e_6\rangle$;
\item for $\mathfrak{su}(2)\oplus\mathfrak{su}(2)\oplus\R$,
$\mathfrak k=\langle e_1+e_4\rangle$ and
$\mathfrak m=\langle e_2,e_3,e_5,e_6,e_7,e_1-e_4\rangle$.
\end{itemize}
Let $T(p)=(0,-2p_3,2p_2,0)$, which satisfies $B(T(p),q)=-B(p,T(q))$. In all three cases
\[
de^5=0,\qquad de^6=\beta_{u},\qquad d\beta_p=\lambda\,\beta_{T(p)}\wedge e^6,
\]
with $(\lambda,u)=\big(2,(1,0,0,-1)\big)$, $\big(2,(-1,0,0,-1)\big)$ and
$\big(1,(-\tfrac12,0,0,\tfrac12)\big)$, respectively. Hence
\[
d\omega=-v_5\,\beta_{u}\wedge e^5+\lambda\,\beta_{T(v)}\wedge e^6,\qquad
d\psi_+=B(y,u)\,e^{1234}-\lambda\,\beta_{T(x)}\wedge e^{56},
\]
and $d\psi_-$ is obtained by replacing $(x,y)$ with $(\tilde x,\tilde y)$. Moreover
$\omega\wedge d\omega=-v_5B(v,u)\,e^{12345}$, so that
\[
\nu_1=-\frac{v_5\,B(v,u)}{B(v,v)}\,e^5 .
\]

\begin{prop}\label{prop:T-classes}
Let $(\omega,\psi_+)$ be an invariant $\mathrm{SU}(3)$-structure on one of the homogeneous
spaces corresponding to $\mathfrak{sl}(2,\R)\oplus\mathfrak{sl}(2,\R)\oplus\R$,
$\mathfrak{su}(2)\oplus\mathfrak{sl}(2,\R)\oplus\R$ or
$\mathfrak{su}(2)\oplus\mathfrak{su}(2)\oplus\R$. Then:
\begin{enumerate}[label=(\roman*)]
\item It is half-flat if and only if $w_2=w_3=0$ and, respectively, $v_1=v_4$ and
$w_5=w_8$; $v_4=-v_1$ and $w_8=-w_5$; $v_1=v_4$ and $w_5=w_8$.
\item On the first two spaces it is never quasi-K\"ahler. On the third one, quasi-K\"ahler
structures exist, both coupled and non-coupled.
\item Co-coupled structures exist on the second and third spaces, but not on the first one.
\item $\mathrm{SU}(3)$-structures with nonzero totally skew-symmetric Nijenhuis tensor and non-integrable
$J$ exist on the second and third spaces, but not on the first one. They are almost CYT.
\item $J$ is integrable if and only if $v=(v_1,0,0,v_4)$, $x=(0,w_2,w_3,0)$ and
$y=(0,w_6,w_7,0)$, with $v_1v_4<0$. These structures are never SKT. Moreover, writing
$|y|^2=w_6^2+w_7^2$:
\begin{enumerate}[label=(\alph*)]
\item on $\mathfrak{sl}(2,\R)\oplus\mathfrak{sl}(2,\R)\oplus\R$, they are never balanced nor
CYT, and they are locally conformally K\"ahler if and only if $v_4=-v_1$;
\item on $\mathfrak{su}(2)\oplus\mathfrak{sl}(2,\R)\oplus\R$, they are never locally
conformally K\"ahler; they are balanced if and only if $v_4=-v_1$, and CYT if and only if
$(v_1+v_4)|y|^2=-4\,\mathrm{sgn}(v_1)\,v_1^2v_4^2$, which forces $|v_4|>|v_1|$, so that CYT
structures are not balanced;
\item on $\mathfrak{su}(2)\oplus\mathfrak{su}(2)\oplus\R$, they are never balanced; they are
locally conformally K\"ahler if and only if $v_4=-v_1$, and CYT if and only if
$|v_1-v_4|\,|y|^2=4v_1^2v_4^2$.
\end{enumerate}
\end{enumerate}
\end{prop}

\begin{proof}
(i) We have $d(\omega^2)=2\,\omega\wedge d\omega=-2v_5B(v,u)\,e^{12345}$, and $d\psi_+=0$
means $T(x)=0$ and $B(y,u)=0$. Since $T(x)=(0,-2w_3,2w_2,0)$, the first condition is
$w_2=w_3=0$. For the three values of $u$, the conditions $B(v,u)=B(y,u)=0$ read
$v_1=v_4$ and $w_5=w_8$; $v_1+v_4=0$ and $w_5+w_8=0$; and $v_1=v_4$ and $w_5=w_8$,
respectively.

(ii) Since $d\omega\neq0$, the structure is quasi-K\"ahler if and only if
$d\omega=c_1\psi_++c_2\psi_-$ with $(c_1,c_2)\neq(0,0)$, that is,
$-v_5u=c_1x+c_2\tilde x$ and $\lambda T(v)=c_1y+c_2\tilde y$. On the second space, the first
equation gives $u\in\mathrm{span}(x,y)$, which is impossible because $B(u,u)=2>0$ and $B$ is
negative definite on $\mathrm{span}(x,y)$. On the first space, by \eqref{eq:tilde-xy}, a direct
computation gives
\[
\det(v;\,-v_5u;\,2T(v);\,e_4)=(c_1^2+c_2^2)\det(v;\,x;\,y;\,e_4)>0,
\]
while the left-hand side equals $4v_5(v_2^2+v_3^2)\le0$, since $v_5<0$. On the third space,
examples are given in Table~\ref{tab:SU2SU2examples}.

(iii) On the second and third spaces, examples are given in Tables~\ref{tab:SU2SL2examples}
and~\ref{tab:SU2SU2examples}. On the first space, a co-coupled structure is half-flat, so
$v_1=v_4$, $x=(w_1,0,0,w_4)$ and $y=(w_5,w_6,w_7,w_5)$. The components along $e^{56}$ of
$d\psi_-=\sigma_0\,\omega^2$, with $\sigma_0\neq0$, give $-2T(\tilde x)=2\sigma_0v_5\,v$.
Hence $v_1=v_4=0$ and, since $\tilde x_2=-\frac{B(x,x)w_6}{\sqrt G}$ and
$\tilde x_3=-\frac{B(x,x)w_7}{\sqrt G}$,
\[
w_6=\frac{\sigma_0v_5\sqrt G}{2B(x,x)}\,v_3,\qquad
w_7=-\frac{\sigma_0v_5\sqrt G}{2B(x,x)}\,v_2 .
\]
Then $\det(v;x;y;e_4)=w_1(v_3w_6-v_2w_7)=\frac{\sigma_0w_1v_5\sqrt G}{2B(x,x)}(v_2^2+v_3^2)$,
so the orientation condition in \eqref{eq:SO31conditions} gives $\sigma_0w_1>0$. On the other
hand, the components along $e^{1234}$ give $B(\tilde y,u)=\sigma_0B(v,v)$, that is,
\[
B(y,y)\,(w_4-w_1)=-2\sigma_0\sqrt G\,(v_2^2+v_3^2).
\]
Since $B(x,x)=2w_1w_4<0$, the sign of $w_4-w_1$ is that of $-w_1$, and since $B(y,y)<0$,
the left-hand side has the sign of $w_1$, while the right-hand side has the sign of
$-\sigma_0$, which is that of $-w_1$. This is a contradiction.

(iv) If the Nijenhuis tensor is totally skew-symmetric, then $\pi_2=\sigma_2=0$, so
$-\lambda T(x)$ is a combination of $v,x,y$ whose coefficient of $v$ is
$\frac{2v_5B(y,u)}{B(v,v)}$, and similarly for $\tilde x,\tilde y$. Taking $B$ with $v$
gives the two scalar equations
\[
\lambda B(x,T(v))=2v_5\,B(y,u),\qquad \lambda B(\tilde x,T(v))=2v_5\,B(\tilde y,u).
\]
Taking $B$ with $n$, and using that $\mathrm{span}(x,\tilde x)=\mathrm{span}(x,y)$, gives
$B(p,T(n))=0$ for all $p\in\mathrm{span}(x,y)$; since also $B(T(n),n)=0$, we get
$T(n)\in\R v$. 
We show that, on the first space, the condition
that the Nijenhuis tensor is totally skew-symmetric
forces $J$ to be integrable.
Recall that $\widetilde{x}$ and $\widetilde{y}$
are defined in \eqref{eq:tilde-xy}. We can write
\[
y=cx+d\widetilde{x},
\qquad
\widetilde{y}=c\widetilde{x}-dx,
\]
where
$c=\frac{B(x,y)}{B(x,x)},
\,
d=-\frac{\sqrt{G}}{B(x,x)}>0.$
Let $n$ be a nonzero vector $B$-orthogonal to
$v,x,y$, as introduced after \eqref{eq:SO31conditions}. Since $B$ has
signature $(1,3)$, we have $B(n,n)>0$. We choose the sign of $n$ so that $n_1+n_4>0$. 
Since $B(n,n)>0$, we have $n_1n_4>0$;
together with $n_1+n_4>0$ this gives
$n_1>0$. Recall that
$y=cx+d\widetilde{x}$ with $d>0$,
so the orientation condition in \eqref{eq:SO31conditions} gives
$\det(v,x,\widetilde{x},e_4)>0$.
Since $n$ is $B$-orthogonal to
$v,x,\widetilde{x}$, the coefficient of $n$
in the decomposition of $e_4$ in the basis
$(v,x,\widetilde{x},n)$ equals
\[
\frac{B(e_4,n)}{B(n,n)}
=\frac{n_1}{B(n,n)}>0,
\]
and therefore
$\det(v,x,\widetilde{x},n)>0$.
The two scalar equations above give
\[
B(x,T(v))
 =\frac{2v_5}{\lambda}
   \bigl(cB(x,u)+dB(\widetilde{x},u)\bigr),\quad
B(\widetilde{x},T(v))
=\frac{2v_5}{\lambda}
   \bigl(cB(\widetilde{x},u)-dB(x,u)\bigr).
\]
Since $B(x,\widetilde{x})=0$ and
$B(\widetilde{x},\widetilde{x})=B(x,x)$,
these identities imply
\[
\det(v,u,T(v),n)
=-\frac{2v_5d}{\lambda B(x,x)^2}
\bigl(B(x,u)^2+B(\widetilde{x},u)^2\bigr)
\det(v,x,\widetilde{x},n)\geq 0.
\]
Moreover, the inequality is strict unless
$B(x,u)=B(\widetilde{x},u)=0.$
On the first space, $u=(1,0,0,-1)$.
Since $T(n)\in\mathbb Rv$, either
$n_2=n_3=0$ or $v_1=v_4=0$.
In both cases, a direct computation gives
$\det(v,u,T(v),n)
=-2(n_1+n_4)(v_2^2+v_3^2)\leq0,$
where the inequality follows from the choice
$n_1+n_4>0$.

Consequently, $B(x,u)=B(\widetilde{x},u)=0,$
and hence
$B(y,u)=B(\widetilde{y},u)=0.$
Comparing the $e^{1234}$-components of
$d\psi_+$ and $d\psi_-$ gives
$\pi_0=\sigma_0=0$.
Therefore $J$ is integrable.

On the other two spaces, examples of
non-integrable structures with totally
skew-symmetric Nijenhuis tensor are given
in the tables. The last claim follows
from Lemma~\ref{lem:aCYT}.

(v) Suppose that $J$ is integrable. Then $d\psi_\pm$ are combinations of
$\beta_x\wedge e^{56}$ and $\beta_y\wedge e^{56}$, so $T(x),T(\tilde x)\in\mathrm{span}(x,y)$,
and hence $T$ maps $\mathrm{span}(x,y)$ into itself. If some $p\in\mathrm{span}(x,y)$ has
$(p_2,p_3)\neq(0,0)$, then $T(p)=(0,-2p_3,2p_2,0)$ and $T(T(p))=-4(0,p_2,p_3,0)$ are linearly
independent vectors of $\mathrm{span}(x,y)$, so $\mathrm{span}(x,y)=\{p_1=p_4=0\}$.
Otherwise $\mathrm{span}(x,y)=\{p_2=p_3=0\}$, which contains $(1,0,0,0)$, with $B=0$, a
contradiction. Hence $x=(0,w_2,w_3,0)$ and $y=(0,w_6,w_7,0)$, and $B(v,x)=B(v,y)=0$ gives
$v_2=v_3=0$, so $B(v,v)=2v_1v_4<0$. Conversely, for such structures $B(y,u)=B(\tilde y,u)=0$
and $T$ preserves $\mathrm{span}(x,y)$, so $J$ is integrable. Then $T(v)=0$ and
$d\omega=-v_5\beta_u\wedge e^5$.

The structure is balanced if and only if $\nu_1=0$, i.e.\
$B(v,u)=0$, and locally conformally K\"ahler if and only if $d\omega=\nu_1\wedge\omega$,
i.e.\ $u\in\R v$; since $v=(v_1,0,0,v_4)$ with $v_1v_4<0$, this gives the stated conditions.
Since $T(u)=0$, the form $\beta_u$ is closed and of type $(1,1)$, so
$T^B=J\,d\omega=-v_5\beta_u\wedge Je^5$, where $Je^5=c_5e^5+c_6e^6$ with $c_6\neq0$, and
$dT^B=-v_5c_6\,\beta_u\wedge de^6=-v_5c_6B(u,u)\,e^{1234}\neq0$, since $B(u,u)=-2,\,2,\,-\tfrac12$,
respectively. Finally, a direct computation using Theorem~\ref{thm:FF-rhoB} gives the CYT
conditions. On the first space they read $4v_1^2v_4^2+|v_1-v_4|\,|y|^2=0$, which has no
solutions. On the second space, the condition forces $\mathrm{sgn}(v_1+v_4)=-\mathrm{sgn}(v_1)$,
i.e.\ $|v_4|>|v_1|$.
\end{proof}

\begin{table}[h]
\centering
\renewcommand{\arraystretch}{1.3}
\begin{tabular}{|c|c|c|c|c|}
\hline
class & $v$ & $v_5$ & $x$ & $y$ \\
\hline
half-flat & $(0,0,1,0)$ & $-1$ & $(1,0,0,-1)$ & $(0,1,0,0)$ \\
LCK & $(1,0,0,-1)$ & $-1$ & $(0,1,0,0)$ & $(0,0,1,0)$ \\
\hline
\end{tabular}
\caption{Examples of special invariant $\mathrm{SU}(3)$-structures on
$(\mathrm{SL}(2,\R)\times\mathrm{SL}(2,\R)\times Z)/\mathrm U(1)$.}
\label{tab:SL2SL2examples}
\end{table}

\begin{table}[h]
\centering
\renewcommand{\arraystretch}{1.3}
\begin{tabular}{|c|c|c|c|c|}
\hline
class & $v$ & $v_5$ & $x$ & $y$ \\
\hline
half-flat & $(0,0,1,0)$ & $-1$ & $(1,0,0,-1)$ & $(0,1,0,0)$ \\
co-coupled & $(0,6,0,0)$ & $-\tfrac32$ & $(-1,0,0,9)$ & $(0,0,18,0)$ \\
almost CYT & $(0,1,0,0)$ & $-1$ & $(-\tfrac12,0,\tfrac12,2)$ & $(2,0,0,-4)$ \\
balanced & $(1,0,0,-1)$ & $-1$ & $(0,1,0,0)$ & $(0,0,1,0)$ \\
CYT & $(1,0,0,-2)$ & $-2$ & $(0,1,0,0)$ & $(0,0,4,0)$ \\
\hline
\end{tabular}
\caption{Examples of special invariant $\mathrm{SU}(3)$-structures on
$(\mathrm{SU}(2)\times\mathrm{SL}(2,\R)\times Z)/\mathrm U(1)$.}
\label{tab:SU2SL2examples}
\end{table}

\begin{table}[h]
\centering
\renewcommand{\arraystretch}{1.3}
\begin{tabular}{|c|c|c|c|c|}
\hline
class & $v$ & $v_5$ & $x$ & $y$ \\
\hline
half-flat & $(0,0,1,0)$ & $-1$ & $(1,0,0,-1)$ & $(0,1,0,0)$ \\
coupled & $(0,1,0,0)$ & $-1$ & $(-\tfrac12,0,0,\tfrac12)$ & $(0,0,2,0)$ \\
quasi-K\"ahler & $(0,1,0,0)$ & $-2$ & $(0,0,1,0)$ & $(2,0,0,-2)$ \\
co-coupled & $(0,2,0,0)$ & $-1$ & $(-1,0,0,1)$ & $(0,0,4,0)$ \\
almost CYT, case (A) & $(\tfrac35,\tfrac45,0,-\tfrac35)$ & $-2$ &
$(-\tfrac45,\tfrac35,1,\tfrac45)$ & $(\tfrac45,-\tfrac35,1,-\tfrac45)$ \\
almost CYT, case (B) & $(0,1,0,0)$ & $-2$ & $(-1,0,1,1)$ & $(1,0,1,-1)$ \\
LCK, not CYT & $(1,0,0,-1)$ & $-1$ & $(0,1,0,0)$ & $(0,0,1,0)$ \\
LCK and CYT & $(1,0,0,-1)$ & $-\sqrt2$ & $(0,1,0,0)$ & $(0,0,\sqrt2,0)$ \\
\hline
\end{tabular}
\caption{Examples of special invariant $\mathrm{SU}(3)$-structures on
$(\mathrm{SU}(2)\times\mathrm{SU}(2)\times\R)/\mathrm U(1)$.}
\label{tab:SU2SU2examples}
\end{table}

\begin{cor}\label{cor}
The existence of invariant $\mathrm{SU}(3)$-structures in the special classes on the spaces of
Theorem~\ref{thm: main} is summarized in Table~\ref{tab:summary}. In particular:
\begin{enumerate}[label=(\roman*)]
\item every space admits invariant half-flat $\mathrm{SU}(3)$-structures;
\item only the twistor spaces $\mathrm{SO}(4,1)/\mathrm{U}(2)$ and $\mathrm{SU}(2,1)/\mathbb T^2$ admit invariant
generalized Calabi--Yau or symplectic half-flat structures;
\item no space admits invariant nearly K\"ahler $\mathrm{SU}(3)$-structures.
\end{enumerate}
\end{cor}

\begin{table}[h]
\centering
\renewcommand{\arraystretch}{1.35}
\setlength{\tabcolsep}{3pt}
\scriptsize
\begin{tabular}{|l|c|c|c|c|c|c|c|c|c|c|c|c|}
\hline
$G/K$ & HF & GCY & SHF & cpl & co-cpl & qK & Herm & LCK & bal & SKT & CYT & aCYT \\
\hline
$\mathrm{SO}(4,1)/\mathrm{U}(2)$
 & \checkmark$^{\circ}$ & \checkmark$^{\circ}$ & \checkmark$^{\circ}$ & \checkmark & -- & \checkmark$^{*}$ & -- & -- & -- & -- & -- & -- \\
$\mathrm{SU}(2,1)/\mathbb T^2$
 & \checkmark$^{\circ}$ & \checkmark$^{\circ}$ & \checkmark$^{\circ}$ & \checkmark & -- & \checkmark$^{*}$ & -- & -- & -- & -- & -- & -- \\
$\mathrm{U}(2,1)/\mathrm{SU}(2)$
 & \checkmark & -- & -- & -- & -- & -- & \checkmark$^{\circ}$ & \checkmark$^{*\circ}$ & -- & -- & -- & -- \\
$(\mathrm{SU}(3)\times\R)/\mathrm{SU}(2)$
 & \checkmark & -- & -- & \checkmark & \checkmark & \checkmark & \checkmark$^{\circ}$ & \checkmark$^{*\circ}$ & -- & -- & \checkmark$^{\circ}$ & \checkmark \\
$(\mathrm{SO}(3,1)\times Z)/\mathrm{U}(1)$
 & \checkmark & -- & -- & \checkmark & \checkmark & \checkmark & -- & -- & -- & -- & -- & \checkmark \\
$(\mathrm{SL}(2,\R)^2\times Z)/\mathrm{U}(1)$
 & \checkmark & -- & -- & -- & -- & -- & \checkmark & \checkmark & -- & -- & -- & -- \\
$(\mathrm{SU}(2)\times\mathrm{SL}(2,\R)\times Z)/\mathrm{U}(1)$
 & \checkmark & -- & -- & -- & \checkmark & -- & \checkmark & -- & \checkmark & -- & \checkmark & \checkmark \\
$(\mathrm{SU}(2)^2\times\R)/\mathrm{U}(1)$
 & \checkmark & -- & -- & \checkmark & \checkmark & \checkmark & \checkmark$^{\circ}$ & \checkmark$^{\circ}$ & -- & -- & \checkmark$^{\circ}$ & \checkmark \\
\hline
\end{tabular}
\caption{Invariant $\mathrm{SU}(3)$-structures in the special classes. A \checkmark$^{*}$
means that every structure in the preceding class belongs to the class: every invariant
$\mathrm{SU}(3)$-structure for qK, and every Hermitian one for LCK. A $^{\circ}$ marks
existence results already known (see the discussion below).}
\label{tab:summary}
\end{table}

The entries marked with $^{\circ}$ in Table~\ref{tab:summary} were already known. Invariant
symplectic half-flat structures on the twistor spaces $\mathrm{SO}(4,1)/\mathrm{U}(2)$ and
$\mathrm{SU}(2,1)/\mathbb T^2$ were found by Podest\`a and Raffero \cite{PR19} (see also
\cite{Xu} for $\mathrm{SO}(4,1)/\mathrm{U}(2)$). Invariant Hermitian structures on the spaces with $\mathrm{SU}(2)$-isotropy
were described in \cite{AKW14}. Finally, the compact spaces
$\mathrm{SU}(3)/\mathrm{SU}(2)\times S^1$ and $\mathrm{SU}(2)^2/S^1\times S^1$, which
correspond to the same Lie algebra pairs as $(\mathrm{SU}(3)\times\R)/\mathrm{SU}(2)$ and
$(\mathrm{SU}(2)^2\times\R)/\mathrm U(1)$, admit invariant LCK and CYT Hermitian metrics
\cite{LM26}. To the best of our knowledge, the remaining structures are new.  These include
all the invariant special $\mathrm{SU}(3)$-structures with non-integrable $J$ on the spaces
with $\mathrm U(1)$-isotropy, and the Hermitian ones on
$(\mathrm{SL}(2,\R)^2\times Z)/\mathrm U(1)$ and
$(\mathrm{SU}(2)\times\mathrm{SL}(2,\R)\times Z)/\mathrm U(1)$.

\begin{proof}
Each entry follows from Propositions~\ref{prop:u21-classes}--\ref{prop:T-classes},
Lemmas~\ref{lem:nosymplectic-cocycle} and~\ref{lem:aCYT},  Remark \ref{Remark7} and the
examples in Tables~\ref{tab:SO31examples}--\ref{tab:SU2SU2examples}.
\end{proof}

\section{Hitchin flow and holonomy $\mathrm{G_2}$ manifolds}\label{sec:hitchin}

Hitchin introduced in \cite{Hit01} a method to construct  seven-dimensional Riemannian manifolds with holonomy contained in $\mathrm{G_2}$. The construction  starts from fixing a compact oriented manifold $M$ endowed with a half-flat $\operatorname{SU(3)}$-structure $(\omega,\psi_{\pm})$.

Let $(\omega(t),\psi_\pm(t))$ be a family of
$\mathrm{SU}(3)$-structures defined on an interval
$I\subset\mathbb R$ containing $0$, satisfying
the Hitchin flow equations
\begin{equation}\label{eq:Hit1}
\partial_t\psi_+=d\omega,
\end{equation}
\begin{equation}\label{eq:Hit2}
\partial_t\sigma=-d\psi_-,
\end{equation}
where $\sigma(t):=\frac12\omega(t)^2$,
such that $\psi_+(0)=\psi_+$ and $\sigma(0)=\sigma  :=\frac12\omega^2$.
 Such a system is referred to as the \emph{Hitchin flow}.
By \cite[Theorem 8]{Hit01}  the $3$-form
\[
\varphi=\omega\wedge dt + \psi_+, \qquad t\in I
\]
defines a torsion-free $\mathrm{G_2}$-structure on $M\times I$. In particular, the induced metric $g_\varphi=dt^2+h_t$ is Ricci-flat and has holonomy contained in $\mathrm{G_2}$.

We study the Hitchin flow starting from
invariant half-flat $\mathrm{SU}(3)$-structures
on some of the compact Clifford--Klein forms
considered in this paper, focusing on solutions
yielding metrics with full holonomy $\mathrm{G_2}$.
Related constructions using invariant
$\mathrm{SU}(3)$-structures and the Hitchin flow
can be found in
\cite{ChiossiFino06,CLSS11,BCFG15}.
For other constructions of cohomogeneity-one
metrics with holonomy $\mathrm{G_2}$, see, for instance,
\cite{FHN21}.

\begin{lemma}\label{lem:fullG2}
Let $G/K$ be a six-dimensional homogeneous space,
where $G$ has a  noncompact simple Lie algebra.
Suppose that the isotropy representation has no
nonzero fixed vectors and that a $G$-invariant
torsion-free $\mathrm{G_2}$-structure on $G/K\times I$
induces a metric
$g=dt^2+h_t,$
where $h_t$ is not constant in $t$.
Then $g$ has full holonomy $\mathrm{G_2}$.
\end{lemma}

\begin{proof}  
Suppose that the restricted holonomy is a proper
subgroup of $\mathrm{G_2}$. By the holonomy classification
and the local de Rham decomposition theorem,
the universal cover admits a nonzero parallel
vector field.
The infinitesimal action of $\mathfrak g$ on the
universal cover preserves the finite-dimensional
space $\mathcal P$ of parallel vector fields and
induces a Lie algebra homomorphism
$\mathfrak g\longrightarrow\mathfrak{so}(\mathcal P).$
Since $\mathfrak g$ is noncompact and simple,
this homomorphism is trivial.
Thus every parallel vector field is
$G$-invariant.

Since the isotropy representation has no
nonzero fixed vectors tangent to $G/K$,
such a vector field must be of the form
$V=f(t)\partial_t$.

For every vector field $E$ tangent to the
homogeneous orbits, we have
\[
\nabla_E V=f(t)L_tE,
\qquad
L_t=\frac12h_t^{-1}\dot h_t.
\]
Moreover, $\nabla_{\partial_t}V=0$ implies
that $f$ is constant. Since $h_t$ is not
constant, $L_t$ is nonzero somewhere.
Consequently, $V$ cannot be a nonzero
parallel vector field, a contradiction.

Hence the restricted holonomy is $\mathrm{G_2}$.
Since the holonomy is contained in $\mathrm{G_2}$,
the full holonomy is also $\mathrm{G_2}$.
\end{proof}

\subsection{The twistor space
$\mathrm{SO}(4,1)/\mathrm{U}(2)$}\label{subsec:hit-so41} 

By Proposition~\ref{prop:so41-classes}, the invariant
half-flat $\mathrm{SU}(3)$-structures on
$\mathrm{SO}(4,1)/\mathrm{U}(2)$ are given by
\begin{align*}
\omega &=r(e^{12}+e^{34})+\frac{w^2}{r^2}e^{56},\\
\psi_+&=w(e^{135}-e^{146}-e^{236}-e^{245}),\\
\psi_-&=w(e^{136}+e^{145}+e^{235}-e^{246}),
\end{align*}
where $r>0$ and $w\neq 0$. In particular,
\[
\sigma=r^2e^{1234}
+\frac{w^2}{r}(e^{1256}+e^{3456}).
\]
Using the structure equations of Subsection~\ref{subsec:so41},
we obtain
\begin{align*}
d\omega&=\frac{2(w^2-r^3)}{r^2}
(e^{135}-e^{146}-e^{236}-e^{245}),\\
d\psi_+&=0,\\
d\psi_-&=-4w(2e^{1234}-e^{1256}-e^{3456}).
\end{align*}
Consequently, the Hitchin flow equations reduce to
\begin{equation}\label{eq:Hit-so41}
\begin{cases}
\displaystyle \dot r=\frac{4w}{r},\\[6pt]
\displaystyle \dot w=\frac{2(w^2-r^3)}{r^2}.
\end{cases}
\end{equation}
Indeed, the remaining equation
\[
\frac{d}{dt}\left(\frac{w^2}{r}\right)=-4w
\]
is a consequence of this system.

Eliminating $t$ gives the first integral
\[
\frac{w^2}{r}+\frac{r^2}{2}=C,
\]
for some constant $C>0$. Thus,
\[
w^2=Cr-\frac12r^3,
\qquad
\dot r=\pm4\sqrt{\frac Cr-\frac r2},
\]
and the system is integrable by quadratures.
The resulting seven-dimensional metric is
\begin{equation}\label{eq:metric-so41}
\begin{aligned}
g_\varphi=dt^2
+r\bigl((e^1)^2+(e^2)^2
        +(e^3)^2+(e^4)^2\bigr)
+\frac{w^2}{r^2}
\bigl((e^5)^2+(e^6)^2\bigr).
\end{aligned}
\end{equation}

Notice that the system is invariant under
$r(t)\longmapsto c^2r(t/c),
w(t)\longmapsto c^3w(t/c),$
for $c>0$, which induces a homothety of
the corresponding metrics. Since
$C\mapsto c^4C$, any two metrics in this
family are locally homothetic, up to a
time translation and possibly a reversal
of the time coordinate.

The initial $\mathrm{SU}(3)$-structure is symplectic half-flat
if and only if $w(0)^2=r(0)^3$.
Although this condition is not preserved
by the Hitchin flow, such structures provide
initial data for the same evolution system.

In fact, every regular solution of \eqref{eq:Hit-so41} yields a
metric with full holonomy $\mathrm{G_2}$. Indeed, the
isotropy representation of $\mathrm U(2)$ has no nonzero
fixed vectors, and $\dot r=4w/r\neq0$.
The conclusion therefore follows from
Lemma~\ref{lem:fullG2}.

 Up to homothety, the metric \eqref{eq:metric-so41} agrees
on its regular set with the hyperbolic
twistor disk-bundle metric constructed
by Albuquerque \cite{Albuquerque}.
This construction is closely related to
the $\mathrm{G_2}$-holonomy metrics associated with
twistor spaces studied by Gibbons, Page
and Pope in \cite{GPP90}. See also the  work
of Bryant and Salamon \cite{BryantSalamon89}.

 \subsection{ The homogeneous space
$\mathrm{SU}(2,1)/\mathbb{T}^2$}\label{subsec:hit-su21}

{\sloppy
By Proposition~\ref{prop:su21-classes}, the invariant half-flat
$\mathrm{SU}(3)$-structures on $\mathrm{SU}(2,1)/\mathbb{T}^2$
are given by
\par}
\begin{align*}
\omega &=
-v_1 e^{12}+v_2 e^{34}
-\frac{w^2}{v_1v_2}e^{56},\\
\psi_+ &=
w(-e^{136}-e^{145}-e^{235}+e^{246}),\\
\psi_- &=
w(e^{135}-e^{146}-e^{236}-e^{245}),
\end{align*}
where $v_1<0<v_2$ and $w\neq 0$.
In particular,
\[
\sigma=-v_1v_2e^{1234}
+\frac{w^2}{v_2}e^{1256}
-\frac{w^2}{v_1}e^{3456}.
\]
Using the structure equations of Subsection~\ref{subsec:su21},
we obtain
\begin{align*}
d\omega &=
\left(-v_1-v_2+\frac{w^2}{v_1v_2}\right)
(-e^{136}-e^{145}-e^{235}+e^{246}),\\
d\psi_+ &=0,\\
d\psi_- &=
4w(e^{1234}+e^{1256}-e^{3456}).
\end{align*}
Consequently, the Hitchin flow equations become
\begin{equation}\label{eq:Hit-su21}
\begin{cases}
\displaystyle
\dot w=-v_1-v_2+\frac{w^2}{v_1v_2},\quad
\displaystyle
\frac{d}{dt}(v_1v_2)=4w,\\[6pt]
\displaystyle
\frac{d}{dt}\left(\frac{w^2}{v_2}\right)
=-4w,\quad
\displaystyle
\frac{d}{dt}\left(\frac{w^2}{v_1}\right)
=-4w.
\end{cases}
\end{equation}

Setting $A=v_1v_2<0$, the last three
equations give the first integrals
\begin{equation}\label{eq:first-integrals-su21}
A+\frac{w^2}{v_2}=C_1,
\qquad
A+\frac{w^2}{v_1}=C_2,
\end{equation}
for some constants $C_1,C_2$.
Consequently,
$w^4=A(C_1-A)(C_2-A).$
Since $\dot A=4w$, the Hitchin flow
reduces to the scalar equation
\begin{equation}\label{eq:scalar-su21}
\dot A=
\pm4\bigl[A(C_1-A)(C_2-A)\bigr]^{1/4}.
\end{equation}
Thus, the system is integrable by quadratures.
More precisely, locally one has
\[
t-t_0=
\pm\frac14
\int_{A(t_0)}^{A(t)}
\frac{ds}
{\bigl[s(C_1-s)(C_2-s)\bigr]^{1/4}}.
\]

The resulting seven-dimensional metric is
\begin{equation}\label{eq:metric-su21}
\begin{aligned}
g_\varphi=dt^2
+(-v_1)\bigl((e^1)^2+(e^2)^2\bigr)+v_2\bigl((e^3)^2+(e^4)^2\bigr)
-\frac{w^2}{v_1v_2}
\bigl((e^5)^2+(e^6)^2\bigr).
\end{aligned}
\end{equation}

The initial $\mathrm{SU}(3)$-structure is
symplectic half-flat if and only if
\[
w(0)^2=v_1(0)v_2(0)
\bigl(v_1(0)+v_2(0)\bigr).
\]
Although this condition is not preserved
by the Hitchin flow, such structures
provide initial data for the same
evolution system.

For instance, if
$v_1(0)=a<0,
v_2(0)=b>0,
w(0)=w_0,$
with $w_0^2=ab(a+b)$, then
$\dot w(0)=0$, but
\[
\ddot w(0)=
-\frac{8(a^2+ab+b^2)}{w_0}\neq 0.
\]
In this case, the constants in
\eqref{eq:first-integrals-su21} are
$C_1=a^2+2ab, \,
C_2=b^2+2ab.$

To describe the geometry of the resulting
metrics, let
\[
X=-v_1,\qquad
Y=v_2,\qquad
Z=-\frac{w^2}{v_1v_2}.
\]
The first integrals can equivalently
be written as
\[
X(Z-Y)=C_1,
\quad
-Y(X+Z)=C_2.
\]
 
Set $p=C_1$ and $B=-C_2$. Then
$p=X(Z-Y), B=Y(X+Z)>0,$
and $B+p=Z(X+Y)>0.$
Interchanging the two noncompact isotropy
summands replaces $(p,B)$ by $(-p,B+p)$.  
This interchange is induced by the automorphism
$g\mapsto U\overline{g}U^{-1}$ of $\mathrm{SU}(2,1)$, where
\[
U=\begin{pmatrix}
0&1&0\\
1&0&0\\
0&0&-1
\end{pmatrix}.
\]
This automorphism preserves $\mathbb{T}^2$ and exchanges the two noncompact isotropy
summands, inducing an isometry between the corresponding metrics~\eqref{eq:metric-su21}.

Thus, up to this interchange, we may assume
$p\geq0$. An overall homothety allows us
to normalize $B=1$. We write
$\kappa=p/B\geq0$.
After possibly reversing the normal coordinate,
we may also assume $w>0$.
Setting $s=XY$, the first integrals become
\[
XY=s,\qquad XZ=s+\kappa,\qquad YZ=1-s.
\]
Consequently,
\begin{equation}\label{eq:flag-family}
X=\sqrt{\frac{s(s+\kappa)}{1-s}},\quad
Y=\sqrt{\frac{s(1-s)}{s+\kappa}},\quad
Z=\sqrt{\frac{(s+\kappa)(1-s)}{s}},
\quad 0<s<1.
\end{equation}
Moreover,
\[
\dot s=-4w,\qquad
w^4=P_\kappa(s):=s(s+\kappa)(1-s).
\]
Since $\dot s\neq0$ on $(0,1)$, every
maximal regular solution traverses this
interval exactly once, up to translation
and reversal of the normal coordinate.
Thus, in general, the three
two-dimensional isotropy summands
of $\mathrm{SU}(2,1)/\mathbb{T}^2$ evolve
with different metric coefficients.

\begin{rmk} The system is closely related to
the triaxial $\mathrm{SU}(3)$-invariant
$\mathrm{G_2}$-holonomy equations studied
by Cleyton and Swann in
\cite{CleytonSwann}. Cohomogeneity-one $\mathrm{G_2}$-holonomy metrics
with principal orbits $\mathrm{SU}(3)/\mathbb{T}^2$
were also studied in \cite{CGLP02a}. The differences in the structure equations reflect the passage from the compact real form $\mathrm{SU}(3)$ to the noncompact real form $\mathrm{SU}(2,1)$. At the level of the first integrals, the two systems are formally related by a change of sign in one metric coefficient. In particular, the corresponding homogeneous principal orbits are noncompact, unlike those in the case of $\mathrm{SU}(3)/\mathbb{T}^2$.
\end{rmk}
\begin{exa}
For instance, consider the initial data
\[
(v_1(0),v_2(0),w(0))
=\left(-1,\frac12,1\right)
\]
and
\[
(v_1(0),v_2(0),w(0))
=\left(-1,\frac15,\frac25\right).
\]
The first structure is half-flat
but not symplectic half-flat,
whereas the second is symplectic
half-flat. The corresponding constants
of integration are, respectively,
\[
(A(0),C_1,C_2)
=\left(-\frac12,\frac32,-\frac32\right)
\]
and
\[
(A(0),C_1,C_2)
=\left(-\frac15,\frac35,-\frac9{25}\right).
\]
\end{exa}
More generally, every regular solution of  \eqref{eq:Hit-su21}
induces a metric with full holonomy $\mathrm{G_2}$.
Indeed, the isotropy representation of $\mathbb{T}^2$
has no nonzero fixed vectors, and
$\dot s=-4w\neq0$.
Thus Lemma~\ref{lem:fullG2} applies.

In particular, the Hitchin flow on
$\SU(2,1)/\mathbb{T}^2$ provides a one-parameter
family of metrics with full holonomy $\mathrm{G_2}$,
including metrics arising from
symplectic half-flat initial structures.

\begin{prop}\label{prop:minimal-orbit}
Every maximal regular solution of the Hitchin flow
on $\SU(2,1)/\mathbb{T}^2$ contains exactly one
symplectic half-flat principal orbit.
This is also the unique minimal principal orbit.
On every compact Clifford--Klein form, it has
maximal volume among the principal orbits
of the same solution.
\end{prop}

\begin{proof}
By the Hitchin flow equations, a principal orbit
is symplectic half-flat if and only if
$\dot w=0$.

Using \eqref{eq:flag-family}, we have
\[
\dot w=-\frac{P_\kappa'(s)}{w^2},
\qquad
P_\kappa'(s)
=-3s^2+2(1-\kappa)s+\kappa.
\]
The polynomial $P_\kappa'$ has exactly one
zero in $(0,1)$, namely
\[
s_\kappa=
\frac{1-\kappa+\sqrt{\kappa^2+\kappa+1}}{3}.
\]
This proves the first assertion.

Let $L_t=\frac12h_t^{-1}\dot h_t$ denote
the shape operator of the principal orbits.
Since each isotropy summand has real dimension
two, we obtain
\[
\operatorname{tr}L_t
=\frac{d}{dt}\log(XYZ)
=2\frac{\dot w}{w}.
\]
Thus a principal orbit is minimal precisely
when it is symplectic half-flat.

Finally, the volume density of a principal
orbit is proportional to
\[
XYZ=w^2=\sqrt{P_\kappa(s)}.
\]
Since $P_\kappa$ has a unique maximum in
$(0,1)$, attained at $s=s_\kappa$, the same
holds for the volumes of the corresponding
compact Clifford--Klein forms.
\end{proof}

\begin{rmk}
The Hitchin flow solutions constructed in Subsections~\ref{subsec:hit-so41} and~\ref{subsec:hit-su21}
are closely related to the geometric description of
supersymmetric domain walls in type IIA supergravity
given by Mayer and Mohaupt \cite{MM}. Indeed, for the family on $\SO(4,1)/\mathrm U(2)$, setting
$H_1=\frac{2w^2}{r},  H_2=r^2,$
and introducing locally a new coordinate $y$ by
$dy/dt=4w(t)$, the evolution equations give
\[
\frac{dH_1}{dy}=-2,\quad
\frac{dH_2}{dy}=2.
\]
Similarly, for the family on $\SU(2,1)/\mathbb{T}^2$, setting
$H_1=\frac{w^2}{v_1},
H_2=\frac{w^2}{v_2},
H_3=v_1v_2,$
the same change of coordinate yields
\[
\frac{dH_1}{dy}=-1,\qquad
\frac{dH_2}{dy}=-1,\qquad
\frac{dH_3}{dy}=1.
\]
Thus, in both cases, the functions $H_i$ are affine in $y$,
as in the vector-multiplet BPS flow equations considered
in \cite{MM}.

Moreover, the resulting torsion-free $\mathrm{G_2}$-metrics
determine local supersymmetric backgrounds of type IIA
supergravity on $\mathbb{R}^{1,2}\times(M^6\times I)$,
equipped with the product metric
$\eta_{1,2}+g_\varphi$, vanishing NS--NS and
Ramond--Ramond fluxes, and constant ten-dimensional
dilaton. Here $M^6$ is a compact Clifford--Klein form
of $\mathrm{SO}(4,1)/\mathrm{U}(2)$ or $\mathrm{SU}(2,1)/\mathbb{T}^2$, respectively,
and $I\subset\mathbb{R}$ is the interval on which
the corresponding Hitchin flow solution is defined.
\end{rmk}

\subsection{Homogeneous spaces with $\mathrm U(1)$-isotropy}\label{subsec:hit-u1}
We also obtain metrics with full holonomy $\mathrm{G_2}$
from invariant half-flat $\mathrm{SU}(3)$-structures
on three homogeneous spaces with $\mathrm U(1)$-isotropy. 
Using the notation of Subsection~\ref{subsec:T}, the Hitchin
flow equations on these three homogeneous spaces
take the form
\[
\begin{aligned}
\dot x&=-v_5u,\quad\
\dot y=\lambda T(v),\\
\frac12\frac{d}{dt}B(v,v)&=-B(\widetilde y,u),\quad
\frac{d}{dt}(v_5v)=\lambda T(\widetilde x),
\end{aligned}
\]
where the parameters satisfy the compatibility
and normalization conditions in \eqref{eq:SO31conditions}.

We consider the initial data
\[
v(0)=(0,0,1,0),\qquad
v_5(0)=-\frac23,\qquad
x(0)=\left(\frac43,0,0,-\frac23\right).
\]
On
$(\SL(2,\mathbb R)^2\times Z)/\mathrm U(1)$
and $(\SU(2)^2\times\mathbb R)/\mathrm U(1)$,
we choose $y(0)=\left(\frac23,1,0,\frac23\right),$
whereas on
$(\SU(2)\times \SL(2,\mathbb R)\times Z)/\mathrm U(1)$
we choose $y(0)=(2,1,0,-2).$

In all three cases, these initial data define
invariant half-flat $\mathrm{SU}(3)$-structures.
The Hitchin flow admits a local solution
starting from each of them.

A direct computation using the Lie brackets
of Table~\ref{table 1} shows that, at $t=0$, the curvature
endomorphisms of the corresponding
seven-dimensional metric span a
$14$-dimensional subspace of
$\mathfrak{so}(7)$.
Since the resulting metrics are induced by
torsion-free $\mathrm{G_2}$-structures, the
Ambrose--Singer theorem implies that
their restricted holonomy is $\mathrm{G_2}$.

Moreover, the maximal-rank condition is open,
so the same conclusion holds for all
initial data in sufficiently small
neighborhoods of these examples. For related constructions of
cohomogeneity-one metrics with holonomy
$\mathrm{G_2}$ and $\SU(2)\times \SU(2)$ symmetry,
see \cite{CGLP02b,FHN21}.

\smallskip

 We conclude this section by determining the
full Lie algebras of local Killing vector fields
of the metrics constructed in Subsections \ref{subsec:hit-su21}
and \ref{subsec:hit-u1}.

\begin{prop} \label{Proposition9}
Consider the five metrics with full holonomy $\mathrm{G_2}$
corresponding to the initial data specified in
Subsections \ref{subsec:hit-su21} and \ref{subsec:hit-u1}.

For each of the two metrics constructed on
$\SU(2,1)/\mathbb{T}^2\times I$, the full Lie algebra of
local Killing vector fields is isomorphic to
$\mathfrak{su}(2,1)$.

For the three metrics constructed in
Subsection \ref{subsec:hit-u1}, the full Lie algebras of
local Killing vector fields are, respectively,
\[
\mathfrak{sl}(2,\mathbb R)\oplus \mathfrak{sl}(2,\mathbb R) \oplus\mathbb R,\quad
\mathfrak{su}(2)\oplus\mathfrak{sl}(2,\mathbb R)
\oplus\mathbb R,\quad
\mathfrak{su}(2)\oplus\mathfrak{su}(2)\oplus\mathbb R.
\]
In particular, the latter three metrics are
pairwise non-locally isometric.
\end{prop}

\begin{proof}
All five metrics are Ricci-flat and non-flat,
since their restricted holonomy is $\mathrm{G_2}$.
As a locally homogeneous Ricci-flat
Riemannian metric is necessarily flat \cite{AlekseevskiiKimelfeld},
every local Killing vector field must be
tangent to the six-dimensional homogeneous
orbits.

Let $R$ be the Riemannian curvature tensor
at $p=(eK,0)$.
The infinitesimal isotropy algebra of the
full local isometry group is contained in
the stabilizer of $R$ in
$\mathfrak{so}(T_p (G/K \times I),g_p)$.

A direct computation using the reductive
Lie brackets and the corresponding initial
data shows that the infinitesimal
stabilizer of $R$ has dimension $2$
for both metrics of Subsection \ref{subsec:hit-su21},
and dimension $1$ for each of the three
metrics of Subsection \ref{subsec:hit-u1}.

Indeed, the linear map
\[
\begin{aligned}
\mathcal D_R:\mathfrak{so}(7)&\longrightarrow
\operatorname{Hom}(\Lambda^2\mathbb R^7,
\mathfrak{so}(7)),\\
A&\longmapsto
\bigl((u,v)\mapsto
[A,R(u,v)]-R(Au,v)-R(u,Av)\bigr)
\end{aligned}
\]
has rank $19$ in the first two cases and
rank $20$ in the remaining three cases.  
Since the metrics are real-analytic, local Killing
fields admit analytic continuation on their
simply connected covers. Thus the dimension
bounds obtained at the chosen points apply
to the full Lie algebras of local Killing fields.

On the other hand, the isotropy representation
is faithful by Remark~\ref{rmk:kernel}, and hence
\[
\chi(\mathfrak{k})\subseteq
\mathfrak{isom}_p\subseteq
\ker\mathcal D_R,
\]
where $\mathfrak{isom}_p$ denotes the
infinitesimal isotropy algebra of the full
local isometry group at $p$.
Since $\dim\mathfrak{k}=2$ in Subsection \ref{subsec:hit-su21}
and $\dim\mathfrak{k}=1$ in Subsection \ref{subsec:hit-u1},
the three algebras have the same dimension.
Thus the homogeneous group actions already
account for all local Killing vector fields.

Finally, the three Lie algebras arising
in Subsection \ref{subsec:hit-u1} are pairwise
non-isomorphic, which proves the last
assertion.
\end{proof}

 We can now classify the metrics arising from the
Hitchin flow on $\SU(2,1)/\mathbb{T}^2$ up to local homothety.

\begin{thm}\label{thm:flag-family}
Consider the metrics obtained by the Hitchin
flow of invariant half-flat $\mathrm{SU}(3)$-structures
on $\SU(2,1)/\mathbb{T}^2$.

Up to homothety, translation and reversal of
the normal coordinate, and interchange of the
two noncompact isotropy summands, the maximal
regular solutions form a one-parameter family
$\{g_\kappa\}_{\kappa\geq0}$.

Every $g_\kappa$ has full holonomy $\mathrm{G_2}$,
and its full Lie algebra of local Killing
vector fields is isomorphic to
$\mathfrak{su}(2,1)$.
Moreover, metrics corresponding to distinct values
of $\kappa$ are not locally homothetic.
\end{thm}

\begin{proof}
 We first show that the parameter $\kappa\geq0$
classifies the maximal regular solutions up
to the stated equivalences.
With the notation of Subsection \ref{subsec:hit-su21}, set
$X=-v_1, Y=v_2,
Z=-\frac{w^2}{v_1v_2}.$ The
first integrals give
\[
p=X(Z-Y),\qquad B=Y(X+Z)>0.
\]
 After possibly interchanging the two
noncompact isotropy summands and applying
a homothety, we may assume
$p=\kappa\geq0$ and $B=1$.

 As shown in \eqref{eq:flag-family}, the
metric coefficients are uniquely determined
by $\kappa$ and $s\in(0,1)$, and
\[
\dot s=-4[P_\kappa(s)]^{1/4},
\quad
P_\kappa(s)=s(s+\kappa)(1-s).
\]
Since the right-hand side never vanishes
in $(0,1)$, every maximal regular solution
traverses this interval exactly once,
up to translation and reversal of the
normal coordinate.
This proves the classification of the
maximal regular trajectories.
By Lemma~\ref{lem:fullG2}, every such
metric has full holonomy $\mathrm{G_2}$.

We now determine its full Lie algebra of
local Killing vector fields.
Since the metric is Ricci-flat and non-flat,
it cannot be locally homogeneous.
Consequently, every local Killing vector
field must be tangent to the
six-dimensional homogeneous orbits:
otherwise, together with the
$\mathfrak{su}(2,1)$-action, it would
generate a locally transitive action.

Suppose first that $\kappa>0$.
The shape operator of the principal orbits
has eigenvalues
\[
-\frac{X+Y+Z}{w},\qquad
\frac{X+Y-Z}{w},\qquad
\frac{X-Y+Z}{w},
\]
each with multiplicity two.
These eigenvalues are pairwise distinct,
since
\[
X(Z-Y)=\kappa>0.
\]
Hence the infinitesimal isotropy algebra
of the full local isometry group preserves
the three two-dimensional eigenspaces. 
These eigenspaces are invariant under the
almost complex structure induced on each
principal orbit.

Since the metric has full holonomy $\mathrm{G_2}$,
every local isometry in the identity
component also preserves the parallel
$\mathrm{G_2}$-structure. Therefore its isotropy
preserves the induced $\mathrm{SU}(3)$-structure
on the tangent space to each orbit.
The isotropy algebra is consequently
contained in $\mathfrak{s}
\bigl(\mathfrak{u}(1)\oplus
\mathfrak{u}(1)\oplus
\mathfrak{u}(1)\bigr),$
which has dimension two.
Since the original isotropy algebra
$\mathfrak{t}^2$ already has dimension two,
we conclude that
\[
\mathfrak{kill}_{\mathrm{loc}}(g_\kappa)
=\mathfrak{su}(2,1)
\qquad(\kappa>0).
\]

For $\kappa=0$, the previous argument
does not apply directly, because two
eigenvalues of the shape operator coincide.
In this case we use the curvature
stabilizer.

For $\kappa=0$, consider the point
$X=Y=Z=w=1$, before normalizing $B=1$.
A direct computation using the reductive
Lie brackets gives
$\dim\operatorname{span}\{R(u,v)\}=14$ and 
$\operatorname{rank}D_R=19,$
where $D_R$ is the map defined in the
proof of Proposition~\ref{Proposition9}.
Thus the infinitesimal stabilizer of the
curvature has dimension two. Since it
contains the isotropy algebra
$\mathfrak{t}^2$, the two coincide.
By analytic continuation of local Killing
fields, the same conclusion holds
throughout the regular solution.
Hence
$\mathfrak{kill}_{\mathrm{loc}}(g_0)
=\mathfrak{su}(2,1).$

It remains to distinguish the metrics
up to local homothety.
Any local homothety induces an
automorphism of their full local
Killing algebras and identifies the
corresponding isotropy subalgebras.

After conjugation, the induced
automorphism preserves the compact
Cartan subalgebra
$\mathfrak{t}^2\subset\mathfrak{su}(2,1)$.
The isotropy representation decomposes
into three inequivalent real
two-dimensional summands.
In the basis of Table~\ref{table 1}, the Killing
form is $B_{\mathfrak g}(A,A)=6\operatorname{tr}(A^2).$
It is negative definite on the
compact-root summand
$\langle e_3,e_4\rangle$ and positive
definite on the two noncompact-root
summands
$\langle e_5,e_6\rangle$ and
$\langle e_7,e_8\rangle$.

Since every Lie algebra automorphism
preserves the Killing form, it must
preserve the compact-root summand
and may only interchange the two
noncompact-root summands.
Moreover, it cannot rescale these
summands independently.
Thus, up to a common positive scaling
factor, the metric coefficients are
preserved or transformed by
$(X,Y,Z)\longmapsto(X,Z,Y).$
Under this interchange,
$(p,B)\longmapsto(-p,B+p).$
It follows that
\[
\mathcal J
=\frac{p^2}{B(B+p)}
=\frac{\kappa^2}{1+\kappa}
\]
is invariant under local homotheties.

Finally,
\[
\frac{d\mathcal J}{d\kappa}
=\frac{\kappa(\kappa+2)}
{(1+\kappa)^2}>0
\qquad(\kappa>0).
\]
Since $\mathcal J(0)=0$, the invariant
is strictly increasing on $[0,\infty)$.

Hence metrics corresponding to
distinct values of $\kappa$ are not
locally homothetic.
\end{proof}

\begin{rmk}  The two metrics constructed in Subsection \ref{subsec:hit-su21}
correspond to $\kappa=1$ and $\kappa=5/3$,
respectively.  The corresponding values of
the invariant $\mathcal J$ are
$\mathcal J(1)=\frac12,$ and 
$\mathcal J(5/3)=\frac{25}{24}.$
Thus these two metrics are not locally
homothetic, as also follows from
Theorem~\ref{thm:flag-family}.

\end{rmk}

\begin{rmk}
The maximal regular solutions of
Theorem~\ref{thm:flag-family} have finite
length in the normal direction.
Indeed, after normalizing $B=1$, this
length is
\[
L_\kappa=
\frac14\int_0^1
\frac{ds}{[s(s+\kappa)(1-s)]^{1/4}}
<\infty.
\]

For $\kappa>0$, both endpoints are
curvature singularities.
Writing $\rho$ for the distance to
an endpoint, the metric coefficients
have the following asymptotic orders:
\[
\begin{array}{c|ccc}
 & X & Y & Z\\ \hline
s\to0 & \rho^{2/3} & \rho^{2/3}
      & \rho^{-2/3}\\
s\to1 & \rho^{-2/3} & \rho^{2/3}
      & \rho^{2/3}.
\end{array}
\]
At a simple zero of $P_\kappa$, let $u=s$ or
$u=1-s$, respectively. Integrating
$|dt|=\frac{|ds|}{4P_\kappa(s)^{1/4}}$
gives $\rho=u^{3/4}F(u)$, where $F$ is
analytic and $F(0)>0$. Hence, by \eqref{eq:flag-family},
each length scale $a=\sqrt{X}$, $\sqrt{Y}$
or $\sqrt{Z}$ is of the form
$a=\rho^\alpha A(\rho^{4/3}),$
where $A$ is analytic, $A(0)>0$, and
$\alpha=\pm 1/3$. Since the corresponding
radial sectional curvature is $-a''/a$,
we obtain
\[
\lim_{\rho\to 0}\rho^2
\left(-\frac{a''}{a}\right)
=\alpha(1-\alpha)
\in\left\{\frac29,-\frac49\right\}.
\]
Thus these endpoints are curvature
singularities and admit no smooth
Riemannian extension.

For $\kappa=0$, the endpoint $s=1$ is still
singular. At the other endpoint, setting
\[ R=\frac{\sqrt{s}}{2},
\quad  H=\sqrt{1-4R^2},\]
the metric can be written as
$g_0=Hh_{\mathbb{CH}^2}
+H^{-1}(dR^2+R^2h_{S^2}),$
where $h_{\mathbb{CH}^2}$ is the base metric
and $h_{S^2}$ is the corresponding
normalized angular metric.
This agrees with the twistor disk-bundle
metric of \cite{Albuquerque}, which
extends smoothly across the zero section.
In particular, none of these metrics admits
a complete smooth extension.

\end{rmk}

\begin{rmk}
The metrics constructed in Subsection~\ref{subsec:hit-u1}
are not locally isometric to the
cohomogeneity-one $\mathrm{G_2}$-metrics with
$SU(2)\times SU(2)$ symmetry and
six-dimensional principal orbits studied
in \cite{CGLP02a, CGLP02b, FHN21}.

Indeed, a local isometry would induce
a subalgebra isomorphic to
$\mathfrak{su}(2)^2$ in the full local
Killing algebra, acting with six-dimensional
orbits. By Proposition~\ref{Proposition9}, the derived
algebras of the full local Killing algebras
of our three metrics are $\mathfrak{sl}(2,\mathbb R)^2,
\mathfrak{su}(2)\oplus\mathfrak{sl}(2,\mathbb R),
 \mathfrak{su}(2)^2.$
Since every semisimple subalgebra lies in
the derived algebra, the first two cases
are excluded. In the third case, the only
possible subalgebra is $\mathfrak{su}(2)^2$,
whose isotropy contains
$\langle e_1+e_4\rangle$ and hence has
five-dimensional orbits, a contradiction.
\end{rmk}

\section{Appendix: Tables}

Recall that
\begin{align*} 
 \sl(n,\R)&=\{A\in \gl(n,\R)\mid \tr A=0\}, \quad  \su(n)=\{A\in \gl(n,\C)\mid A^*=-A, \, \tr A=0\},\\
 \so(p,q)&=\{A\in \gl(p+q,\R)\mid A^t \I_{p,q}=-\I_{p,q} A, \, \tr A=0\}, \\
 \su(p,q)&=\{A\in \gl(p+q,\C)\mid A^* \I_{p,q}=-\I_{p,q}A, \, \tr A=0\}, 
 \end{align*}
 where $n,p,q\in \N, p\geq q$, and $\I_{p,q}=\operatorname{diag}(\I_p,-\I_q)$.

 The following tables list the bases of the
Lie algebras used throughout the paper,
together with their nonzero Lie brackets. These bases were chosen following \cite{PW77,AOS25,BGT22,DdG25,PSWZ77}.

{\renewcommand{\arraystretch}{1.3}
\begin{longtable}{|c|l|}
\hline
$\g$ & Basis and Lie brackets \\
\hline \hline
\endfirsthead
\multicolumn{2}{l}{\textit{Table~\thetable\ (continued)}} \\
\hline
$\g$ & Basis and Lie brackets \\
\hline \hline
\endhead
\multicolumn{2}{r}{\textit{Continued on next page}} \\
\endfoot
\caption{Bases for three-, six- and eight-dimensional simple Lie algebras.}
\label{table 1}
\endlastfoot
 \multirow{2}{*}{$\sl(2,\R)$} &  $e_1=\smatriz{0&1\\0&0}, \quad e_2=\tfrac12 \smatriz{\text{-}1&0\\0&1}, \quad  e_3=\smatriz{0&0\\1&0}$ \\*
& $[e_1,e_2]=e_1, \,[e_1,e_3]=\text{-}2e_2, \,[e_2,e_3]=e_3$
\\ \hline
 \multirow{2}{*}{$\su(2)$} &  $e_1=\tfrac12 \smatriz{0&\text{-}1\\1&0}, \quad e_2= \tfrac{i}{2} \smatriz{\text{-}1&0\\0&1}, \quad e_3= - \tfrac12 \smatriz{0&i\\i&0}$ \\*
 & $[e_1,e_2]=e_3, \,[e_1,e_3]=\text{-}e_2, \,[e_2,e_3]=e_1$ \\ \hline
 \multirow{2}{*}{$\so(3,1)$} &
$\begin{aligned} e_1&=\smatriz{0&0&0&1\\0&0&0&0\\0&0&0&0\\1&0&0&0}, \quad e_2=\smatriz{0&0&0&0\\0&0&0&1\\0&0&0&0\\0&1&0&0}, \quad
e_3=\smatriz{0&0&0&0\\0&0&0&0\\0&0&0&1\\0&0&1&0}, \\  e_4&=\smatriz{0&0&0&0\\0&0&1&0\\0&\text{-}1&0&0\\0&0&0&0}, \quad e_5=\smatriz{0&0&\text{-}1&0\\0&0&0&0\\1&0&0&0\\0&0&0&0}, \quad e_6=\smatriz{0&\text{-}1&0&0\\1&0&0&0\\0&0&0&0\\0&0&0&0}
\end{aligned}$
\\*[1em]
&$\begin{aligned}
\relax [e_1,e_2]&=\text{-}e_6, \,[e_1,e_3]=\text{-}e_5, \,[e_1,e_5]=\text{-}e_3,
[e_1,e_6]=\text{-}e_2, \,[e_2,e_3]=e_4, \,
[e_2,e_4]=e_3,\\
[e_2,e_6]&=e_1, \, [e_3,e_4]=\text{-}e_2, \,[e_3,e_5]=e_1, \,  [e_4,e_5]=e_6, \,[e_4,e_6]=\text{-}e_5, \,
[e_5,e_6]=e_4
\end{aligned}$  \\ \hline
\multirow{2}{*}{$\sl(3,\R)$} &
$\begin{aligned} e_1&=\smatriz{0&0&0\\1&0&0\\0&0&0}, \quad e_2=\tfrac12 \smatriz{1&0&0\\0&\text{-}1&0\\0&0&0}, \quad e_3=\smatriz{0&\text{-}1&0\\0&0&0\\0&0&0}, \quad
e_4=\tfrac16 \smatriz{1&0&0\\0&1&0\\0&0&\text{-}2},\\
e_5&=\smatriz{0&0&1\\0&0&0\\0&0&0}, \quad  e_6=\smatriz{0&0&0\\0&0&1\\0&0&0}, \quad
e_7=\smatriz{0&0&0\\0&0&0\\0&\text{-}1&0}, \quad e_8=\smatriz{0&0&0\\0&0&0\\1&0&0}
\end{aligned}$  \\*[1em]
& $\begin{aligned}
\relax  [e_1,e_2]&=e_1, \,
[e_1,e_3]=2e_2, \,
[e_1,e_5]=e_6, \,
[e_1,e_7]=e_8, \,
[e_2,e_3]=e_3, \,
[e_2,e_5]=\tfrac{e_5}{2}, \\
[e_2,e_6]&=\text{-}\tfrac{e_6}{2}, \,[e_2,e_7]=\tfrac{e_7}{2}, \,[e_2,e_8]=\text{-}\tfrac{e_8}{2}, \,
[e_3,e_6]=\text{-}e_5, \,[e_3,e_8]=\text{-}e_7, \,[e_4,e_5]=\tfrac{e_5}{2}, \\
[e_4,e_6]&=\tfrac{e_6}{2}, \,[e_4,e_7]=\text{-}\tfrac{e_7}{2}, \,[e_4,e_8]=\text{-}\tfrac{e_8}{2}, \,
[e_5,e_7]=e_3, \,
[e_5,e_8]=e_2+3e_4,\\
[e_6,e_7]&=e_2-3e_4, \,
[e_6,e_8]=e_1
\end{aligned}$   \\ \hline
\multirow{2}{*}{$\su(3)$} & $\begin{aligned}
e_1&=\smatriz{0&i&0\\i&0&0\\0&0&0}, \quad e_2=\smatriz{0&1&0\\\text{-}1&0&0\\0&0&0}, \quad e_3=\smatriz{0&0&i\\0&0&0\\i&0&0}, \quad e_4=\smatriz{0&0&1\\0&0&0\\\text{-}1&0&0},\\
e_5&=\smatriz{0&0&0\\0&0&i\\0&i&0}, \quad e_6=\smatriz{0&0&0\\0&0&1\\0&\text{-}1&0}, \quad e_7=\smatriz{i&0&0\\0&\text{-}i&0\\0&0&0}, \quad e_8=\smatriz{0&0&0\\0&i&0\\0&0&\text{-}i}
\end{aligned}$ \\*[1em]
& $\begin{aligned}
\relax
[e_1,e_2]&=\text{-}2e_7, \,
[e_1,e_3]=\text{-}e_6, \,
[e_1,e_4]=e_5, \,
[e_1,e_5]=\text{-}e_4, \,
[e_1,e_6]=e_3, \,
[e_1,e_7]=2e_2,\\
[e_1,e_8]&=\text{-}e_2, \,
[e_2,e_3]=\text{-} e_5, \,
[e_2,e_4]=\text{-}e_6, \,
[e_2,e_5]=e_3, \,
[e_2,e_6]=e_4, \,
[e_2,e_7]=\text{-}2e_1, \\
[e_2,e_8]&=e_1, \,
[e_3,e_4]=\text{-}2(e_7+e_8), \,
[e_3,e_5]=\text{-}e_2, \,
[e_3,e_6]=\text{-}e_1, \,
[e_3,e_7]=e_4, \,
[e_3,e_8]=e_4, \\
[e_4,e_5]&=e_1, \,
[e_4,e_6]=\text{-} e_2, \,
[e_4,e_7]=\text{-}e_3, \,
[e_4,e_8]=\text{-}e_3, \,
[e_5,e_6]=\text{-}2e_8, \,
[e_5,e_7]=\text{-}e_6, \\
[e_5,e_8]&=2e_6, \,
[e_6,e_7]=e_5, \,
[e_6,e_8]=\text{-}2e_5
\end{aligned}$  \\ \hline
\multirow{2}{*}{$\su(2,1)$} &   $\begin{aligned}
e_1&=\smatriz{i&0&0\\0&\text{-}i&0\\0&0&0}, \quad e_2=\smatriz{0&0&0\\0&i&0\\0&0&\text{-}i}, \quad e_3=\smatriz{0&1&0\\\text{-}1&0&0\\0&0&0}, \quad
e_4=\smatriz{0&i&0\\i&0&0\\0&0&0}, \\ e_5&=\smatriz{0&0&1\\0&0&0\\1&0&0}, \quad e_6=\smatriz{0&0&i\\0&0&0\\\text{-}i&0&0}, \quad
e_7=\smatriz{0&0&0\\0&0&1\\0&1&0}, \quad e_8=\smatriz{0&0&0\\0&0&i\\0&\text{-}i&0}
\end{aligned}$ \\*[1em]
&  $\begin{aligned}
\relax   [e_1,e_3]&=2e_4, \, [e_1,e_4]=\text{-}2e_3, \,
[e_1,e_5]=e_6, \,
[e_1,e_6]=\text{-}e_5, \,
[e_1,e_7]=\text{-}e_8, \,
[e_1,e_8]=e_7, \\
[e_2,e_3]&=\text{-}e_4, \,
[e_2,e_4]=e_3, \,
[e_2,e_5]=e_6, \,
[e_2,e_6]=\text{-}e_5, \,
[e_2,e_7]=2e_8, \,
[e_2,e_8]=\text{-}2e_7,\\
[e_3,e_4]&=2e_1, \,
[e_3,e_5]=\text{-}e_7, \,
[e_3,e_6]=\text{-}e_8, \,
[e_3,e_7]=e_5, \,
[e_3,e_8]=e_6, \,
[e_4,e_5]=e_8, \\
[e_4,e_6]&=\text{-}e_7, \,
[e_4,e_7]=e_6, \,
[e_4,e_8]=\text{-}e_5, \,
[e_5,e_6]=\text{-}2(e_1+e_2), \,
[e_5,e_7]=e_3, \,
[e_5,e_8]=\text{-}e_4, \\
[e_6,e_7]&=e_4, \,
[e_6,e_8]=e_3, \,
[e_7,e_8]=\text{-}2 e_2
\end{aligned}$ \\ \hline
\end{longtable}}

{\renewcommand{\arraystretch}{1.3}
\begin{longtable}{|c|l|}
\hline
$\g$ & Basis and Lie brackets \\
\hline \hline
\endfirsthead
\multicolumn{2}{l}{\textit{Table~\thetable\ (continued)}} \\
\hline
$\g$ & Basis and Lie brackets \\
\hline \hline
\endhead
\multicolumn{2}{r}{\textit{Continued on next page}} \\
\endfoot
\caption{Bases of ten-dimensional simple Lie algebras (up to isomorphism).}
\label{table 2}
\endlastfoot
\multirow{2}{*}{$\so(4,1)$} & $\begin{aligned}
e_1&=\smatriz{0&0&0&0&1\\0&0&0&0&0\\0&0&0&0&0\\0&0&0&0&0\\1&0&0&0&0}, \quad e_2=\smatriz{0&0&0&0&0\\0&0&1&0&0\\0&\text{-}1&0&0&0\\0&0&0&0&0\\0&0&0&0&0}, \quad e_3=\smatriz{0&0&0&0&0\\0&0&0&\text{-}1&0\\0&0&0&0&0\\0&1&0&0&0\\0&0&0&0&0}, \\
e_4&=\smatriz{0&0&0&0&0\\0&0&0&0&0\\0&0&0&1&0\\0&0&\text{-}1&0&0\\0&0&0&0&0}, \quad e_5=\smatriz{0&0&0&1&0\\0&0&0&0&0\\0&0&0&0&0\\\text{-}1&0&0&0&\text{-}1\\0&0&0&\text{-}1&0}, \quad
e_6=\smatriz{0&0&1&0&0\\0&0&0&0&0\\\text{-}1&0&0&0&\text{-}1\\0&0&0&0&0\\0&0&\text{-}1&0&0}, \\
e_7&=\smatriz{0&1&0&0&0\\\text{-}1&0&0&0&\text{-}1\\0&0&0&0&0\\0&0&0&0&0\\0&\text{-}1&0&0&0}, \quad e_8=\smatriz{0&0&0&1&0\\0&0&0&0&0\\0&0&0&0&0\\\text{-}1&0&0&0&1\\0&0&0&1&0}, \quad
e_9=\smatriz{0&0&1&0&0\\0&0&0&0&0\\\text{-}1&0&0&0&1\\0&0&0&0&0\\0&0&1&0&0}, \\
e_{10}&=\smatriz{0&1&0&0&0\\\text{-}1&0&0&0&1\\0&0&0&0&0\\0&0&0&0&0\\0&1&0&0&0}
\end{aligned}$ \\*[1em]
& $\begin{aligned}
\relax [e_1,e_5]&=\text{-}e_5,\,
[e_1,e_6]=\text{-}e_6, \,
[e_1,e_7]=\text{-}e_7, \,
[e_1,e_8]=e_8, \,
[e_1,e_9]=e_9, \,
[e_1,e_{10}]=e_{10}, \\
[e_2,e_3]&=e_4, \,
[e_2,e_4]=\text{-}e_3, \,
[e_2,e_6]=e_7, \,
[e_2,e_7]=\text{-}e_6, \,
[e_2,e_9]=e_{10}, \,
[e_2,e_{10}]=\text{-}e_9, \\
[e_3,e_4]&=e_2, \,
[e_3,e_5]=\text{-}e_7, \,
[e_3,e_7]=e_5, \,
[e_3,e_8]=\text{-}e_{10}, \,
[e_3,e_{10}]=e_8, \,
[e_4,e_5]=e_6, \\
[e_4,e_6]&=\text{-}e_5, \,
[e_4,e_8]=e_9, \,
[e_4,e_9]=\text{-}e_8, \,
[e_5,e_8]=2e_1, \,
[e_5,e_9]=2e_4, \,
[e_5,e_{10}]=\text{-}2e_3, \\
[e_6,e_8]&=\text{-}2e_4, \,
[e_6,e_9]=2e_1, \,
[e_6,e_{10}]=2e_2, \,
[e_7,e_8]=2e_3, \,
[e_7,e_9]=\text{-}2e_2, \,
[e_7,e_{10}]=2e_1
\end{aligned}$ \\ \hline
\multirow{2}{*}{$\so(3,2)$} & $\begin{aligned}
e_1&=\smatriz{0&1&0&0&0\\\text{-}1&0&0&0&0\\0&0&0&0&0\\0&0&0&0&0\\0&0&0&0&0}, \quad e_2=\smatriz{0&0&1&0&0\\0&0&0&0&0\\\text{-}1&0&0&0&0\\0&0&0&0&0\\0&0&0&0&0}, \quad e_3=\smatriz{0&0&0&0&0\\0&0&1&0&0\\0&\text{-}1&0&0&0\\0&0&0&0&0\\0&0&0&0&0}, \\
e_4&=\smatriz{0&0&0&0&0\\0&0&0&0&0\\0&0&0&0&0\\0&0&0&0&1\\0&0&0&\text{-}1&0}, \quad e_5=\smatriz{0&0&0&1&0\\0&0&0&0&0\\0&0&0&0&0\\1&0&0&0&0\\0&0&0&0&0}, \quad
e_6=\smatriz{0&0&0&0&1\\0&0&0&0&0\\0&0&0&0&0\\0&0&0&0&0\\1&0&0&0&0}, \\
e_7&=\smatriz{0&0&0&0&0\\0&0&0&1&0\\0&0&0&0&0\\0&1&0&0&0\\0&0&0&0&0}, \quad e_8=\smatriz{0&0&0&0&0\\0&0&0&0&1\\0&0&0&0&0\\0&0&0&0&0\\0&1&0&0&0}, \quad e_9=\smatriz{0&0&0&0&0\\0&0&0&0&0\\0&0&0&1&0\\0&0&1&0&0\\0&0&0&0&0}, \\
e_{10}&=\smatriz{0&0&0&0&0\\0&0&0&0&0\\0&0&0&0&1\\0&0&0&0&0\\0&0&1&0&0}
\end{aligned}$ \\*[1em]
& $\begin{aligned}
\relax [e_1,e_2]&=\text{-}e_3, \,
[e_1,e_3]=e_2, \,
[e_1,e_5]=\text{-}e_7, \,
[e_1,e_6]=\text{-}e_8, \,
[e_1,e_7]=e_5, \,
[e_1,e_8]=e_6, \\
[e_2,e_3]&=\text{-}e_1, \,
[e_2,e_5]=\text{-}e_9, \,
[e_2,e_6]=\text{-}e_{10}, \,
[e_2,e_9]=e_5, \,
[e_2,e_{10}]=e_6, \,
[e_3,e_7]=\text{-}e_9, \\
[e_3,e_8]&=\text{-}e_{10}, \,
[e_3,e_9]=e_7, \,
[e_3,e_{10}]=e_8, \,
[e_4,e_5]=\text{-}e_6, \,
[e_4,e_6]=e_5, \,
[e_4,e_7]=\text{-}e_8, \\
[e_4,e_8]&=e_7, \,
[e_4,e_9]=\text{-}e_{10}, \,
[e_4,e_{10}]=e_9, \,
[e_5,e_6]=e_4, \,
[e_5,e_7]=e_1, \,
[e_5,e_9]=e_2, \\
[e_6,e_8]&=e_1, \,
[e_6,e_{10}]=e_2, \,
[e_7,e_8]=e_4, \,
[e_7,e_9]=e_3, \,
[e_8,e_{10}]=e_3, \,
[e_9,e_{10}]=e_4
\end{aligned}$ \\ \hline
\end{longtable}}

\clearpage

\noindent\textbf{Acknowledgments.}
Anna Fino and Tommaso Sferruzza are partially supported by GNSAGA of INdAM.  Tommaso Sferruzza held an INdAM fellowship and is partially supported by FAPESP grant 2026/05626-5. Alejandro Tolcachier was partially supported by the PRIN 2022 project ``Interactions between Geometric Structures and Function Theories'' (code 2022MWPMAB) and by CONICET, and would like to thank the Universit\`a di Torino, where this work was initiated, for its warm hospitality.

\subsection*{Disclosure on the use of AI} During the preparation of this paper, the authors used ChatGPT (OpenAI) to double-check the computations and to polish the presentation of the paper.

\bigskip
\begingroup
\footnotesize

\noindent
\textsc{Anna Fino}

\smallskip
\noindent
Dipartimento di Matematica ``Giuseppe Peano'',
Universit\`a di Torino,
Via Carlo Alberto 10, 10123 Torino, Italy;
Department of Mathematics and Statistics,
Florida International University,
Miami, FL 33199, USA.

\smallskip
\noindent
\textit{Email:}
\texttt{annamaria.fino@unito.it},
\texttt{afino@fiu.edu}

\bigskip
\noindent
\textsc{Tommaso Sferruzza}

\smallskip
\noindent
Instituto de Matem\'atica, Estat\'istica e
Computa\c{c}\~ao Cient\'ifica (IMECC),
Universidade Estadual de Campinas (UNICAMP),
Campinas, SP, Brazil.

\smallskip
\noindent
\textit{Email:}
\texttt{tommaso.sferruzza@gmail.com}

\bigskip
\noindent
\textsc{Alejandro Tolcachier}

\smallskip
\noindent
FAMAF, Universidad Nacional de C\'ordoba and CIEM, CONICET, 
  Av. Medina Allende s/n, Ciudad Universitaria \\ 
 X5000HUA C\'ordoba, Argentina.

\smallskip
\noindent
\textit{Email:}
\texttt{atolcachier@unc.edu.ar}

\endgroup

\end{document}